\documentclass[11pt]{amsart}
\usepackage[margin=1in]{geometry}
\usepackage{amsmath,amssymb,amsthm,mathtools}
\usepackage{float,booktabs,graphicx,enumitem,xcolor,array,longtable}
\usepackage[colorlinks=true,linkcolor=blue!50!black,citecolor=blue!50!black,urlcolor=blue!50!black]{hyperref}

\newtheorem{theorem}{Theorem}[section]
\newtheorem{proposition}[theorem]{Proposition}
\newtheorem{lemma}[theorem]{Lemma}
\newtheorem{corollary}[theorem]{Corollary}
\newtheorem{conjecture}[theorem]{Conjecture}
\theoremstyle{definition}
\newtheorem{definition}[theorem]{Definition}
\newtheorem{remark}[theorem]{Remark}
\newtheorem{example}[theorem]{Example}

\newcommand{\Z}{\mathbb{Z}}
\newcommand{\Q}{\mathbb{Q}}
\newcommand{\R}{\mathbb{R}}
\newcommand{\C}{\mathbb{C}}
\newcommand{\F}{\mathbb{F}}
\newcommand{\T}{\mathbb{T}}
\newcommand{\eps}{\varepsilon}
\newcommand{\Nm}{\operatorname{Nm}}
\DeclareMathOperator{\sgn}{sgn}
\newcommand{\Tr}{\operatorname{Tr}}
\newcommand{\SU}{\mathrm{SU}}
\newcommand{\SL}{\mathrm{SL}}
\newcommand{\GL}{\mathrm{GL}}
\newcommand{\St}{\mathrm{St}}
\newcommand{\e}{\mathbf{e}}
\newcommand{\cO}{\mathcal{O}}
\newcommand{\cC}{\mathcal{C}}
\newcommand{\Jac}[2]{\left(\tfrac{#1}{#2}\right)}
\newcommand{\one}{\mathbf 1}
\newcommand{\Pil}{\mathfrak{P}}
\newcommand{\Uch}{\operatorname{Uch}}
\makeatletter
\renewcommand{\subsubsection}{\@startsection{subsubsection}{3}{\z@}%
  {3\p@\@plus2\p@}{-.5em}{\normalfont\bfseries}}
\makeatother

\title{On modular data of Lie type}
\author{Andrew Schopieray}
\address{Department of Mathematics, SUNY Plattsburgh}
\email{ascho013@plattsburgh.edu}
\date{December 31, 2026}

\usepackage{caption}
\begin{document}

\begin{abstract}
We introduce deformations of the characters of finite groups of Lie type via Deligne--Lusztig theory specialized at units in real number fields, and call the resulting character tables modular data of Lie type. Explicit modular data in relative rank one, that is $\SL_2$, $\SU_3$, and the Suzuki and Ree groups, is presented as a hands-on introduction to a new, yet familiar, world of representation-theoretic tools for studying fusion and modular fusion categories.
\end{abstract}

\maketitle

\section{Introduction}\label{sec:intro}

The rough structure of a modular fusion category \cite{MR3242743} is governed by a pair of matrices $(S,T)$, its \emph{modular data}, much as the character table of a finite group dictates many of its own qualities. Most known examples come from finite groups \cite{CGR} or from quantum groups at roots of unity \cite{SchPrimer}, and those that resist both descriptions have been called \emph{exotic}; a large supply comes from quadratic categories \cite{EG11,EG,GSY,GI,Izumi}. Evans and Gannon \cite[\S4.4]{EG} argued that the simplicity of their modular data speaks against this label. They might affectionately be called \emph{lumpers} in the field of biology. Charles Darwin wrote ``\emph{it is good to have hair-splitters \& lumpers}'' \cite{darwin}: those who aim to see everything as distinct and those who aim to see everything as connected. The author is a lumper too, and agrees that these data are not exotic. The reason presented here has far-reaching implications for the discovery of new fusion and modular fusion categories: they, and others like them, should be viewed through the lens of the representation theory of finite groups of Lie type.

To see why, take the character table of a finite group of Lie type which is organized by Deligne--Lusztig theory and its generalizations \cite{DL,Lusztig} (see \cite{Carter,DigneMichel,GeckMalle} for textbook accounts); much of it is polynomial in a parameter $q$, a prime power. We replace $q$ by a unit in a real number field. The finite tori become the groups of fixed points of $wF$, $w\in W$, on a real torus. Here $W$ is the Weyl group, and $F$ plays the role of the Frobenius map; in the simplest case it is multiplication by the unit. The additional input is a \emph{level}, a compatible family of quadratic forms on these groups. The output is a pair $(S,T)$. When it is modular data, we call it \emph{modular data of Lie type}. Our construction was heavily motivated and inspired by Grossman and Izumi \cite{GI}, who impressively computed the rank one (i.e.\ $\mathrm{SL}_2$) modular data without the broader context we introduce here.

In terms of representations, a modular datum is a projective representation of $\SL_2(\Z)$ together with a distinguished basis, the simple objects; for a modular fusion category its kernel is a congruence subgroup \cite{NSCong}. The basis is the hard part, but Deligne--Lusztig theory provides it. Each finite torus with its quadratic form carries a Weil representation of $\SL_2(\Z)$ \cite{Stromberg}, and the Deligne--Lusztig elements are a basis of its invariants under the Weyl group of the torus. The labels of simples graft these representations together: at the points where tori meet, the unipotent characters combine vectors from different Weil representations, beginning with the tensor unit, which has a component in every one of them. This gives the \emph{uniform space} $U$ (Section~\ref{sec:uniform}), and the Deligne--Lusztig signs decide which levels are allowed (Theorem~\ref{thm:uniform}). What remains is a representation on $U^\perp$, given by a matrix $X$, that the tori do not see. In relative rank one it is small, of dimension at most $12$, and it is built from cyclic groups of order $2$ and $3$, no matter how large the tori are (Table~\ref{tab:blocks}).

The details are described here for real quadratic units of norm one; further generalizations are left to future work. The smallest case, $\SL_2$, comes first, as everything there can be written down by hand (Section~\ref{sec:SL2odd}). The general construction (Section~\ref{sec:general}) has the same shape. It starts from the labels of simples, the twists and the part of $S$ that is visible to Deligne--Lusztig theory (Definitions~\ref{def:genlabels}, \ref{def:genmult} and~\ref{def:genlevel}). On this part the $\SL_2(\Z)$ relations hold exactly when the Gauss sums of the level match the Deligne--Lusztig signs (Theorem~\ref{thm:uniform}), and in relative rank one a single explicit formula produces such levels (Theorem~\ref{thm:levelk}, Proposition~\ref{prop:twisted}). One generalized Clebsch--Gordan rule then computes the products of all Deligne--Lusztig elements (Theorem~\ref{thm:uniformCG}). The main result, Theorem~\ref{thm:rankone}, gives explicit modular data in relative rank one: for $\SL_2$ (Sections~\ref{sec:SL2odd}, \ref{sec:even}), $\SU_3$ (Section~\ref{sec:SU3}), the Suzuki groups ${}^2B_2$ \cite{SuzukiGroups}, and the Ree groups ${}^2G_2$ \cite{Ree} (Section~\ref{sec:suz}).  A subset of the modular data arising from the Suzuki and Ree groups is conjecturally realized by the adjoint subcategories of the doubles of highly stretched near-groups \cite{SWY} of type $\mathbb{Z}/(N^2-2)+2N(N^2-2)$ and $\mathbb{Z}/(3N^2-4)+(3N^2-1)(3N^2-4)$ for odd $N\geq3$ (Conjectures~\ref{conj:SY} and~\ref{conj:reeNG}), but copious other undescribed examples of fusion and modular fusion categories are suggested by this data (Section~\ref{sec:future}). Matters of categorical existence are the largest questions we leave open (Section~\ref{sec:SY}) since the volume of novel modular data presented here is staggering. Like the \emph{lamia}, \emph{manticore}, and \emph{unicorn} which graced bestiaries across centuries \cite{topsell}, many of these species of modular data may turn out to be spurious, i.e.\ not categorifiable.  But some of these categories are known to exist \cite{EG11,GSY,HeLiu,RW}, and it is our opinion that there is a yet-to-be-determined uniform representation-theoretic construction on the categorical level that we are seeing a combinatorial shadow of here. For example, we conjecture that the algebra of functions on a flag variety $G/B$ has a counterpart here, an \'etale algebra from which near-group and Haagerup--Izumi categories arise (Section~\ref{sec:algebras}).

This document is intended to be read as it was written: page-by-page. The notation is collected in Appendix~\ref{app:notation} if one gets lost, and the statistics of some low rank examples are listed in Appendix~\ref{app:low}.  To improve readability, proofs of certain routine computational results such as verifying integrality and positivity of the fusion coefficients are omitted. We hope that this manuscript will inspire far more questions than it answers.

\section{\texorpdfstring{A first example: $\SL_2$ at odd $n$}{A first example: SL2 at odd n}}\label{sec:SL2odd}

In this warm-up, $\eps>1$ is a unit of norm one in a real quadratic field, $n=\eps+\eps^{-1}-2$, and $I$ is a lattice of rank two in this field with $\eps I=I$. The group $W=\{1,s\}$ acts on $\T=(I\otimes\R)/I$ by $s=-1$, and we put $A_1=\ker(\eps-1)$ and $A_{(2)}=\ker(\eps+1)$. These groups have the orders $n=(\eps-1)^2/\eps$ and $n+4=(\eps+1)^2/\eps$, and the entire set-up is illustrated in Figure \ref{fig:SL2} below. A pair $(S,T)$ of matrices indexed by a finite set of labels with a distinguished label $\one$ \emph{satisfies the $\SL_2(\Z)$ relations} if $S$ is symmetric and unitary, $S^2$ is a permutation matrix fixing $\one$, $T$ is diagonal of finite order with $T_{\one\one}=1$, and $(ST)^3=pS^2$ for a scalar $p$; the \emph{central charge} $c\in\Q/8\Z$ is defined by $p=e^{2\pi ic/8}$. Such a pair is \emph{modular data} if moreover $S_{\one a}$ is real and nonzero for every label $a$ and the Verlinde coefficients $N_{ab}^c=\sum_xS_{ax}S_{bx}\overline{S_{cx}}/S_{\one x}$ are non-negative integers; we write $a\otimes b=\sum_cN_{ab}^c\,c$. The \emph{dimensions} are $d_a=S_{\one a}/S_{\one\one}$. We write $\e(z)=e^{2\pi iz}$, and $\Jac aN$ is the Jacobi symbol.

For any finite abelian group $A$ with a nondegenerate quadratic form $q:A\to\C^\times$ let $\langle x,y\rangle=q(x+y)\,q(x)^{-1}q(y)^{-1}$ be its bilinear form. The pointed modular fusion category $\cC(A,q)$ \cite{MR3242743} has
\begin{equation}\label{eq:pointed}
P=|A|^{-1/2}\big(\langle x,y\rangle^{-1}\big)_{x,y\in A},\qquad Q=\operatorname{diag}(q(x)),\qquad\text{and}\qquad (PQ)^3=g\,P^2,
\end{equation}
with $g$ the phase of the Gauss sum $\sum_{x\in A}q(x)$.

\subsection{Labels, twists and the \texorpdfstring{$S$}{S}-matrix}
The finite reductive group $\SL_2(\F_q)$ has two kinds of maximal tori, cyclic of the orders $q-1$ and $q+1$. For even $q$ its irreducible characters are the trivial character, the Steinberg character of degree $q$, and those that come from nontrivial characters of the tori up to inversion: the principal series of degree $q+1$ and the cuspidal characters of degree $q-1$. We replace $q$ by $\eps$ and the characters of the tori by the points of $A_1$ and $A_{(2)}$.

\displaywidowpenalty=10000 
Let $n$ be odd. The $n+3$ labels in our modular data are $\one$, $\St$, $c_x=c_{-x}$ for $x\in A_1\setminus0$, and $d_y=d_{-y}$ for $y\in A_{(2)}\setminus0$. They are combined into \emph{Deligne--Lusztig elements}, one for each point of the tori:
\begin{equation}\label{eq:R}
R_1(x)=\begin{cases}c_x&x\ne0\\ \one+\St&x=0\end{cases}\quad(x\in A_1),\qquad
R_s(y)=\begin{cases}-d_y&y\ne0\\ \one-\St&y=0\end{cases}\quad(y\in A_{(2)}).
\end{equation}
\displaywidowpenalty=50 
The additional input is a \emph{level}. This is a pair of nondegenerate quadratic forms, $q_1$ on $A_1$ and $q_s$ on $A_{(2)}$. We write $\langle\ ,\ \rangle_1$, $\langle\ ,\ \rangle_s$ for their bilinear forms and $g_1$, $g_s$ for the phases of their Gauss sums.

For the standard lattice $I=\Z[\eps]$ the two groups are cyclic, generated by $\varpi_1=(\eps-1)^{-1}$ and $\varpi_2=(\eps+1)^{-1}$. For $k$ prime to $n(n+4)$ the \emph{level $k$} is
\begin{equation}\label{eq:SL2k}
q_1(j\varpi_1)=\e\big(kj^2/n\big),\qquad q_s(j\varpi_2)=\e\big(kj^2/(n+4)\big),
\end{equation}
and every level over $\Z[\eps]$ is of this form, because $n$ and $n+4$ are odd and coprime. The twists are the values of the level, $T=\operatorname{diag}(\theta)$ with $\theta_\one=\theta_\St=1$, $\theta_{c_x}=q_1(x)$, $\theta_{d_y}=q_s(y)$, and $S$ is defined by
\begin{equation}\label{eq:SR}
S\,R_1(x)=\frac1{\sqrt n}\sum_{x'\in A_1}\langle x,x'\rangle_1^{-1}R_1(x'),\qquad S\,R_s(y)=-\frac1{\sqrt{n+4}}\sum_{y'\in A_{(2)}}\langle y,y'\rangle_s^{-1}R_s(y').
\end{equation}
So each torus contributes a pointed category \eqref{eq:pointed}, the second one with the Deligne--Lusztig sign $-1$. As $\one$ and $\St$ are $\frac12(R_1(0)\pm R_s(0))$, $S$ is this symmetric matrix, with $\alpha_1=n^{-1/2}$, $\alpha_s=(n+4)^{-1/2}$:
\[
\begin{array}{c|cccc}
 & \one & \St & c_{x'} & d_{y'}\\\hline
\one & \tfrac12(\alpha_1-\alpha_s) & \tfrac12(\alpha_1+\alpha_s) & \alpha_1 & \alpha_s\\
\St & & \tfrac12(\alpha_1-\alpha_s) & \alpha_1 & -\alpha_s\\
c_x & & & \alpha_1\big(\langle x,x'\rangle_1+\langle x,x'\rangle_1^{-1}\big) & 0\\
d_y & & & & -\alpha_s\big(\langle y,y'\rangle_s+\langle y,y'\rangle_s^{-1}\big)
\end{array}
\]
We write $\SL_2(\eps,I)$ for the pair $(S,T)$, and $\SL_2(\eps,I)_k$ at the level $k$. We omit $I$ if $I=\Z[\eps]$, and $k$ if a statement holds at every level. The product of $(S,T)$ with a pointed datum is what Evans and Gannon expect for the double of a near-group category $G+|G|$, $|G|=n$ odd \cite[\S4.4]{EG} (Table~\ref{tab:EGlabels}).

\begin{table}[H]
\centering\small
\begin{tabular}{llllll}
\toprule
\cite{EG} & index & number & dimension & $\GL_2(\F_q)$ & here\\
\midrule
$a_g$ & $g\in G$ & $n$ & $1$ & $\alpha\circ\det$ & $g\boxtimes\one$\\
$b_h$ & $h\in G$ & $n$ & $\delta+1=\eps$ & $\St\cdot(\alpha\circ\det)$ & $h\boxtimes\St$\\
$c_{k,l}=c_{l,k}$ & $k\ne l$ in $G$ & $\frac12n(n-1)$ & $\delta+2=\eps+1$ & $R_{T_1}(\alpha,\beta)$, $\alpha\ne\beta$ & $\frac12(k+l)\boxtimes c_{(k-l)/2}$\\
$d_{m,\gamma}=d_{m,-\gamma}$ & $m\in G$, $\gamma\in G'\setminus0$ & $\frac12n(n+3)$ & $\delta=\eps-1$ & $-R_{T_s}(\theta)$, $\theta\ne\theta^q$ & $m\boxtimes d_\gamma$\\
\bottomrule
\end{tabular}
\caption{The labels of $\mathcal{MD}_{G,G'}(Q,Q')$ \cite[\S4.4]{EG} for $G=A_1$, $G'=A_{(2)}$, $\delta=\eps-1$; the characters of $\GL_2(\F_q)$, with split torus $T_1$ and non-split torus $T_s$; and the labels of $\cC(A_1,q_1^{-1})\boxtimes\SL_2(\eps,I)$ (Theorem~\ref{thm:EG}, where this $q_1^{-1}$ is $q_2|_{A_1}$).}\label{tab:EGlabels}
\end{table}
\vspace{-7pt}

\begin{figure}[ht]
\centering
\includegraphics[width=\textwidth]{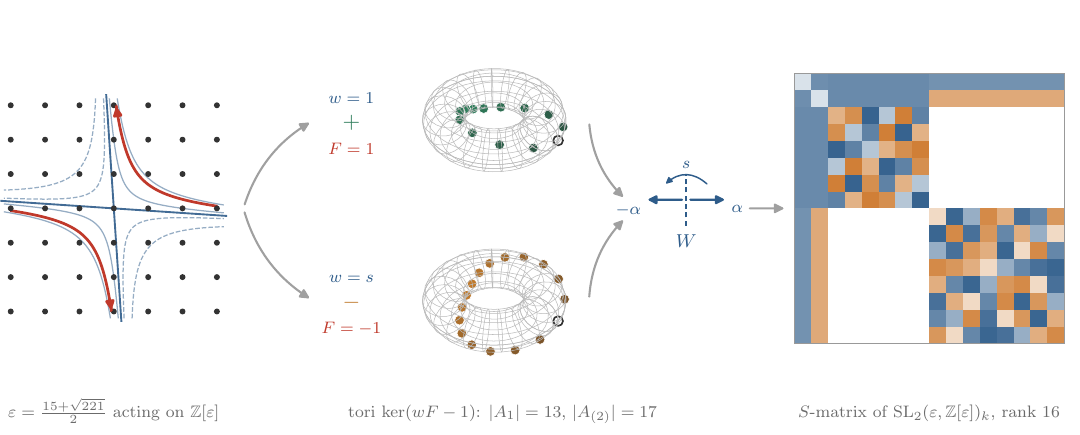}
\caption{The datum $\SL_2(\eps)_2$ for $n=13$. Left: $\eps=\frac12(15+\sqrt{221})$ acting on $\Z[\eps]$. Middle: the tori $A_1\cong\Z/13$ and $A_{(2)}\cong\Z/17$, on which $F=\eps$ acts as $1$ and as $-1$, and their folding by $W=\{1,s\}$. Right: the $16\times16$ matrix $S$.}\label{fig:SL2}
\end{figure}

\begin{theorem}\label{thm:S}\label{thm:modular}
Let $n$ be odd, $I$ any lattice and $(q_1,q_s)$ any level.
\begin{enumerate}
\item $S$ is real and $S^2=1$.
\item The dimensions of $\one$, $\St$, $c_x$, $d_y$ are $1$, $\eps$, $\eps+1$, $\eps-1$, the degrees of the irreducible characters of $\SL_2(\F_q)$, $q$ even, read at $q=\eps$. The global dimension is $S_{\one\one}^{-2}=\eps\,n(n+4)=\eps^{-1}(\eps^2-1)^2$.
\item $(ST)^3=p\,S^2$ holds for a scalar $p$ if and only if $g_s=-g_1$, and then $p=g_1$. We call such a level \emph{aligned}. For $I=\Z[\eps]$ the level $k$ is aligned if and only if $\chi_K(k)=-1$, where $\chi_K$ is the quadratic character of $K=\Q(\eps)$, and then $p=\Jac kn\iota_n$ with $\iota_n=1$ or $i$ as $n\equiv1$ or $3\pmod4$. One can always take $k=2$.
\end{enumerate}
\end{theorem}

\begin{proof}
By \eqref{eq:SR}, $S$ and $T$ act on the span of the $R_1(x)$ by the matrices $P$, $Q$ of $\cC(A_1,q_1)$, and on the span of the $R_s(y)$ by $-P$, $Q$ for $\cC(A_{(2)},q_s)$. Together the two spans are the whole space. The matrix $P^2$ is the permutation $x\mapsto-x$, and $R_1(-x)=R_1(x)$, $R_s(-y)=R_s(y)$. So $S^2=1$, and by \eqref{eq:pointed} $(ST)^3$ is $g_1$ on the first span and $-g_s$ on the second. This proves (1) and the criterion in (3). For (2) note that $\sqrt n=(\eps-1)/\sqrt\eps$ and $\sqrt{n+4}=(\eps+1)/\sqrt\eps$.

The field $K$ lies in the field of $n(n+4)$-th roots of unity, and $\chi_K(k)$ is $1$ if the automorphism $\sigma_k:\zeta\mapsto\zeta^k$ is the identity on $K$, and $-1$ if it is not. At the level $k$ the phases are $g_1=\Jac kn\iota_n$ and $g_s=\Jac k{n+4}\iota_n$. So the level is aligned if and only if $\Jac k{n(n+4)}=-1$. As $n(n+4)=(n+2)^2-4\equiv1\pmod4$ and $K=\Q(\sqrt{n(n+4)})$, this symbol is $\chi_K(k)$. It is $-1$ for $k=2$, because $n(n+4)\equiv5\pmod8$.
\end{proof}

This argument is the model for the general construction. Under $S$ and $T$ the Deligne--Lusztig elements behave like the simple objects of two pointed categories, and the relation $(ST)^3=pS^2$ says that the phases of the two Gauss sums agree, up to the sign $-1$ with which the second torus enters.

For an arbitrary lattice aligned levels exist by Theorem~\ref{thm:levelk}. The equation $|A_{(2)}|-|A_1|=4$ and the opposite Gauss phases are exactly the conditions of Grossman--Izumi \cite[\S3.1 and Thm.~3.6]{GI} for groups of odd order. Here the first is $\Nm(\eps+1)-|\Nm(\eps-1)|=4$, and the second comes from the Deligne--Lusztig sign of the second torus.

\begin{example}[$n=1$ and $n=3$]\label{ex:n3}
At $n=1$, $\SL_2(\eps)_2$ has the labels $\one,\St,d_1,d_2$ of dimensions $1,\varphi^2,\varphi,\varphi$, $\varphi=\frac12(1+\sqrt5)$, and is a product of two complex conjugate Fibonacci data. Let $\eps=\frac12(5+\sqrt{21})$, so $n=3$, and let $I=\Z[\eps]$ and $k=2$. The tori are $\Z/3$ and $\Z/7$, and the labels are $\one$, $\St$, $c_1$, $d_3$, $d_1$, $d_2$. With $u_m=2\cos(2\pi m/7)$ one has $S=\mathcal S(\eps)/\sqrt{21\eps}$, where
\[
\mathcal S(q)=\begin{pmatrix}
1 & q & q+1 & q-1 & q-1 & q-1\\
q & 1 & q+1 & -(q-1) & -(q-1) & -(q-1)\\
q+1 & q+1 & -(q+1) & 0 & 0 & 0\\
q-1 & -(q-1) & 0 & -(q-1)u_1 & -(q-1)u_2 & -(q-1)u_3\\
q-1 & -(q-1) & 0 & -(q-1)u_2 & -(q-1)u_3 & -(q-1)u_1\\
q-1 & -(q-1) & 0 & -(q-1)u_3 & -(q-1)u_1 & -(q-1)u_2
\end{pmatrix}
\]
and $T=\operatorname{diag}\big(1,1,e^{4\pi i/3},e^{8\pi i/7},e^{4\pi i/7},e^{2\pi i/7}\big)$. In the columns of $c_1$ and the $d_j$, an entry of $\mathcal S(q)$ is the degree of its column times a value from the generic character table of $\SL_2(\F_q)$, $q$ even, with the roots of unity replaced by values of the level; at $q=4$ that table is the character table of $A_5$. The first two columns follow by symmetry, except for the block on $\{\one,\St\}$. One has $(ST)^3=-i\,S^2$. This is the modular data of the quantum group category of type $G_2$ at level $3$; we write $(G_2)_3$.
\end{example}

\subsection{Fusion rules}
\begin{theorem}[Clebsch--Gordan]\label{thm:CG}
Let $n$ be odd, and let $\Omega=\St+\sum_xc_x+\sum_yd_y$ be the sum of all labels except $\one$. For every lattice $I$ and every level,
\begin{align*}
R_1(x)\otimes R_1(x')&=R_1(x+x')+R_1(x-x')+\Omega && (x,x'\in A_1),\\
R_s(y)\otimes R_s(y')&=R_s(y+y')+R_s(y-y')+\Omega && (y,y'\in A_{(2)}),\\
R_1(x)\otimes R_s(y)&=-\Omega .
\end{align*}
In terms of the simple objects,
\begin{align*}
c_x\otimes c_{x'}&=c_{x+x'}+c_{x-x'}+\Omega, & c_x\otimes d_y&=\Omega,\\
d_y\otimes d_{y'}&=\Omega-d_{y+y'}-d_{y-y'}, & \St\otimes c_x&=\Omega+c_x,\\
\St\otimes\St&=\one+\Omega, & \St\otimes d_y&=\Omega-d_y,
\end{align*}
where a term that lands at the origin is read as $c_0=\one+\St$ on $A_1$ and $d_0=\St-\one$ on $A_{(2)}$. All coefficients are non-negative integers. So $\SL_2(\eps,I)$ is modular data at every aligned level.
\end{theorem}

\begin{proof}
The characters of the Verlinde ring are $\chi_\lambda(Y)=(SY)_\lambda/S_{\one\lambda}$, and they separate elements. By \eqref{eq:SR} their values are
\[
\begin{array}{c|cccc}
 & \lambda=\one & \lambda=\St & \lambda=c_z & \lambda=d_z\\\hline
R_1(x) & \eps+1 & (\eps+1)/\eps & \langle x,z\rangle_1+\langle x,z\rangle_1^{-1} & 0\\
R_s(y) & -(\eps-1) & (\eps-1)/\eps & 0 & \langle y,z\rangle_s+\langle y,z\rangle_s^{-1}\\
\Omega & \eps^2-1 & -(\eps^2-1)/\eps^2 & 0 & 0
\end{array}
\]
For the last row write $\Omega=\frac12\sum_xR_1(x)-\frac12\sum_yR_s(y)=\frac12S\big(\sqrt n\,(\one+\St)+\sqrt{n+4}\,(\one-\St)\big)$ and use $S^2=1$. The first three rules hold for each of the four kinds of characters, and the others follow by \eqref{eq:R}, with $\St=R_1(0)-\one$. In $d_y\otimes d_{y'}$ the points $y+y'$ and $\pm(y-y')$ are distinct because $n+4$ is odd. So the two negative terms are distinct labels, and each occurs once in $\Omega$.
\end{proof}

One can verify that these are a contextualized version of the fusion rules given in Evans and Gannon \cite[\S4.4]{EG}.

\begin{example}[Haagerup--Izumi: one $n$, two lattices]\label{ex:HI}
Let $n=m^2$, $m\ge3$ odd, and $\eta=\frac12(m+\sqrt{m^2+4})$, so $\eps=\eta^2$. The split torus is $A_1\cong(\Z/m)^2$ over $I=\Z[\eta]$ and $A_1\cong\Z/m^2$ over $I=\Z[\eps]$. If $m^2+4$ is squarefree, the first lattice gives $\mathcal Z(\mathcal H_m^{1})$ at suitable levels \cite{EG11,GSY}, and for $m=3$ the second gives $\mathcal Z(\mathcal H_3^{\omega})$ with $\omega\ne1$ \cite{EG11}, \cite[Ex.~12.14]{IzumiNG}. Here $\mathcal H_m^\omega$ denotes a Haagerup--Izumi category for $\Z/m$ whose pointed part $\mathrm{Vec}_{\Z/m}^\omega$ carries the $3$-cocycle $\omega$. The rank and the dimensions agree, but the fusion rules and the twists do not. For $m=11$ both $\Z/125$ and $\Z/25\times\Z/5$ occur \cite[Table~1]{GSY}, as the second tori of $\Z[\eta]$ and of $\Z[\varphi]$.
\end{example}

For odd $n$ the levels $k$ over all lattices $I$ (Theorem~\ref{thm:levelk}) give $\frac12d(n)\,d(n+4)$ data up to relabeling, where $d(n)$ is the number of divisors of $n$. Indeed, the twists determine $(A_1,q_1)$ and $(A_{(2)},q_s)$ up to isometry, $d(n)$ and $d(n+4)$ isometry classes occur, and exactly half of the pairs are aligned, because $n(n+4)$ is not a square. Other aligned levels give more data, and these need not come from unitary modular categories: for $I=\Z[\eta]$ in Example~\ref{ex:HI} with $m=3$, and the forms $\e((x^2+y^2)/3)$ on $A_1\cong(\Z/3)^2$ and $\e(j^2/13)$ on $A_{(2)}\cong\Z/13$, there is no such category \cite{LiuDing}.

\subsection{The picture}\label{sec:pillow1}
\begin{figure}[ht]
\centering
\includegraphics[width=\textwidth]{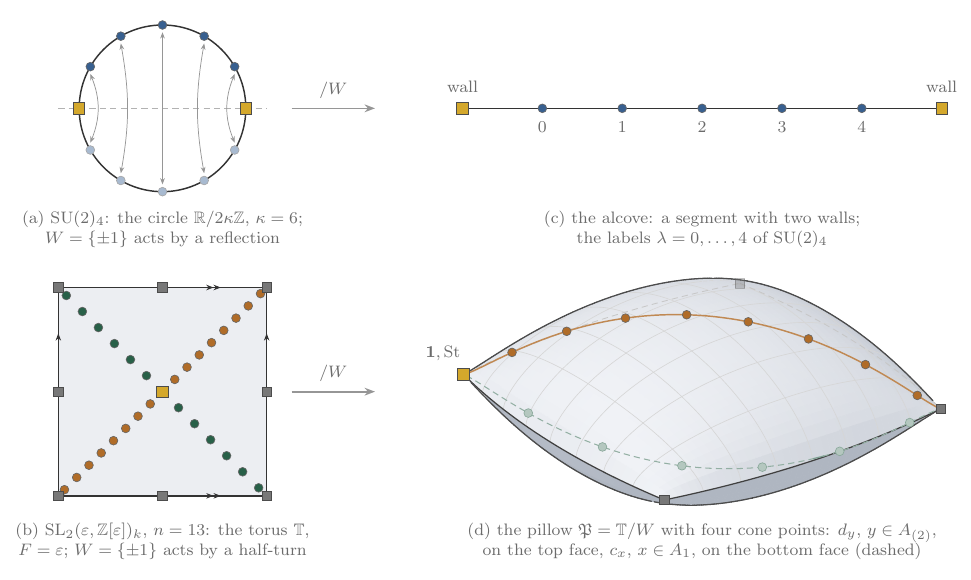}

\vspace{10pt}
{\small
\begin{tabular}{lll}
\toprule
 & $\SU(2)_k$ & $\SL_2(\eps,I)$\\
\midrule
torus & $\R/2\kappa\Z$, with its integer points & $\T=(I\otimes\R)/I$, with $F=\eps$ Anosov\\
Weyl group & $\{\pm1\}$ & $\{\pm1\}$\\
alcove & segment, two walls & pillow $\Pil=\T/\pm1$, four cone points\\
labels & integer points off the walls & $\{\bar x\in\Pil: \bar F\bar x=\bar x\}$, the origin decorated by $\mathrm{Irr}(S_2)$\\
points on a wall & contribute $0$ & the origin contributes $\one\pm\St$\\
fusion eigenvalues & Weyl characters $\chi_\lambda(t)$ & orbit sums $\langle x,z\rangle+\langle x,z\rangle^{-1}$\\
fusion rules & Clebsch--Gordan with reflections & Clebsch--Gordan with one universal correction $\Omega$\\
\bottomrule
\end{tabular}}
\caption{Folding by $W=\{\pm1\}$ for $\SU(2)_4$ and for $\SL_2(\eps,\Z[\eps])_k$, $n=13$. On $\Pil$ the tori $A_{(2)}$ (orange) and $A_1$ (green) lie on the diagonals of the two faces, from the origin to $\frac12(1+\eps)$. Below: the two pictures row by row, $n$ odd.}\label{fig:pillow}
\end{figure}

The modular data of the classical quantum group modular fusion categories $\SU(2)_k$ are governed by a picture \cite{Kac,KacPeterson,Walton}: a circle, its quotient by the Weyl group, and the integer points in the quotient. For $\SL_2(\eps,I)$ there is a second picture of the same kind: the torus is two-dimensional, and the integer points are replaced by the points that a hyperbolic automorphism fixes up to sign. Figure~\ref{fig:pillow} compares the two for odd $n$, with $\kappa=k+2$.

In an oriented basis of $I$, the map $F(x)=\eps x$ of $\T$ is a matrix $\gamma\in\SL_2(\Z)$ of trace $n+2\ge3$, so $F$ is an Anosov (``cat'') map. By Latimer--MacDuffee \cite{LatimerMacDuffee,Taussky}, lattices up to totally positive scaling correspond to $\SL_2(\Z)$-conjugacy classes of such $\gamma$. What we call the  \emph{pillow} is $\Pil:=\T/\pm1$, a sphere with four cone points, the images of the $2$-torsion points of $\T$. The map $F$ descends to a map $\bar F$ of $\Pil$. A point $\bar x\in\Pil$ is fixed by $\bar F$ exactly when $Fx=\pm x$, that is, when $x$ lies on one of the two tori $A_1$ and $A_{(2)}$.

For odd $n$ the origin is the only cone point fixed by $\bar F$, and it lies on both tori. The labels are the fixed points of $\bar F$, where the origin counts twice, for $\one$ and $\St$, because its stabilizer $S_2$ has two irreducible representations. For $I=\Z[\eps]$ the tori are cyclic, and the labels lie on two segments from the origin to $\frac12(1+\eps)$, each a circle folded by $\pm1$ like the alcove of $\SU(2)$. This is the geometric content of the ``smashed sum'' description of these data \cite{EG,GannonNote,GSY,GI}.

\section{The general construction}\label{sec:general}

The general construction follows the order of Section~\ref{sec:SL2odd} and involves a few main components: a coset of a reflection group acting on a torus, which gives a family of finite tori; Lusztig's Jordan decomposition, which gives the labels of simples; a quadratic form on each finite torus, which gives the twists $T$; and a prescribed action on the Deligne--Lusztig elements, which gives $S$ up to a novel block $X$ on the part that Deligne--Lusztig theory does not see.

\subsection{The input}\label{sec:input}
Let $K\subset\R$ be a real quadratic field, with conjugation $\sigma$. Let $V$ be a finite-dimensional $K$-vector space, $W\subset\GL_K(V)$ a nontrivial finite group generated by reflections, and $\Lambda\subset V$ a $\Z$-lattice of full rank $2\dim_KV$ with $W\Lambda=\Lambda$. Let $F\in\GL_K(V)$ satisfy $F\Lambda=\Lambda$ and $FWF^{-1}=W$, and assume that $f-1$ is invertible on $V$ for every $f$ in the coset $WF$ (this holds if no eigenvalue of $F$ is a root of unity). Define
\[
\T_\Lambda:=(\Lambda\otimes\R)/\Lambda,\qquad T_f:=\ker(f-1:\T_\Lambda\to\T_\Lambda),\qquad \text{and}\qquad W_f:=C_W(f)\qquad(f\in WF).
\]
The \emph{tori} $T_f$ are finite groups of order $|\det(f-1\mid\Lambda)|$. The group $W_f$ acts on $T_f$, and $w\in W$ maps $T_f$ onto $T_{wfw^{-1}}$. So up to isomorphism there is one torus for each $W$-class in $WF$. We choose representatives $f_i$ of these classes and write $T_i$, $W_i$ for $T_{f_i}$, $W_{f_i}$, and similarly for everything else that depends on $f$. The \emph{deformed center} is the group of points of $\T_\Lambda$ that are fixed by $W$ and $F$. We fix a subgroup $Z$ of it and write $\overline T_f=T_f/Z$. In all examples except $\GL_r$ and $\mathrm U_r$, where we take $Z=0$, $Z$ is the full deformed center. There its elements are obstructions to modularity: each of them would be transparent, a boson or a fermion. Quotienting by $Z$ removes the bosons, while a fermion leads to super-modular data (Sections~\ref{sec:SL2even} and~\ref{sec:suzeven}).

For $\SL_2$ one has $V=K$, $\Lambda=I$, $W=\{\pm1\}$ and $F=\eps$. The two tori are $T_1=A_1$ for $f=F$ and $T_s=A_{(2)}$ for $f=-F$, and $Z=0$ if $n$ is odd.

The next two notions are needed for $W$ and for the stabilizers of points of $\T_\Lambda$. Let $W'\subset W$ be a subgroup generated by reflections, and let $f\in WF$ normalize it. The coset $W'f$ contains an element $f_0$ that maps some chamber of $W'$ to itself, and $f_0$ is unique up to conjugation by $W'$. So $\eps_{W'}(wf_0):=\det_V(w)$, $w\in W'$, is well defined. For $W'=W$ this is the Deligne--Lusztig sign, and we write $\eps_f=\eps_W(f)$. The product $\eps_f\,\eps_{W'}(f)$ is constant on the coset $W'f$, and we denote it by $\eps(W'f)$.

To every such coset $W'f$ belongs the finite set $\Uch(W'f)$ of its unipotent characters. A unipotent character $\rho$ has a multiplicity $m_\rho(f')\in\Z$ in the Deligne--Lusztig character $R_{f'}(1)$ for every $f'\in W'f$. For Weyl groups this is Lusztig's theory \cite{Lusztig}; for dihedral groups with their exceptional automorphism see \cite{GeckMalleFourier,LusztigCox,MalleImp}, and Table~\ref{tab:unip}. We use only two properties.
\begin{enumerate}
\item[$(\dagger)$] $m_\rho$ is constant on $W'$-classes, and for $f',f''\in W'f$
\[
\sum_{\rho\in\Uch(W'f)}m_\rho(f')\,m_\rho(f'')=\#\{w\in W': wf'w^{-1}=f''\}.
\]
\item[$(\ddagger)$] There is $\one\in\Uch(W'f)$ with $m_\one=1$.
\end{enumerate}
For the cosets of finite groups of Lie type, which include all cosets in this paper, $(\dagger)$ is the orthogonality of the Deligne--Lusztig characters \cite[Thm.~6.8]{DL}, \cite[Thm.~7.3.4]{Carter}, since the unipotent characters are by definition the constituents of the $R_{f'}(1)$, and $(\ddagger)$ says that the trivial character occurs once in every $R_{f'}(1)$ \cite[7.6.5, 7.6.6]{Carter}, \cite[12.13, 12.14]{DigneMichel}.
If $W'=S_r$ and some $f_1\in W'f$ commutes with $W'$, then $\Uch(W'f)$ is the set of irreducible characters of $S_r$, and $m_\rho(wf_1)=\pm\rho(w)$ with a sign that depends only on $\rho$. For $W'=S_2$ these are $\one$ and $\St$, with $m_\St=\eps_{W'}$.

\subsection{Labels}\label{sec:jordan}
For a point $x\in\T_\Lambda$ define
\[
W_x:=\{w\in W: wx-x\in Z\}\qquad\text{and}\qquad\Phi(x):=\{f\in WF: fx=x\}.
\]
Only the points of the tori $T_f$ matter here, those with $\Phi(x)\ne\emptyset$. Such a point is a \emph{wall} if some reflection in $W$ fixes it. Adding a point of $Z$ to $x$ changes none of this, so we also speak of walls in $\T_\Lambda/Z$ and in $\overline T_f$. The origin is a wall. For finite groups of Lie type, $x$ is a semisimple class of the dual group, $W_x$ is the Weyl group of its centralizer, and $\Phi(x)$ is the set of Frobenius maps on it.

\begin{lemma}\label{lem:twocases}
Let the coset be that of $\GL_r$, $\mathrm U_r$, $\SL_r$ or $\SU_r$ with $Z=0$ (Sections~\ref{sec:symplectic} and~\ref{sec:higher}), or let $W$ be $S_2$ or $S_3$, or let the type be ${}^2B_2$ or ${}^2G_2$. If $x$ is a wall, $W_x$ is generated by reflections that fix $x$, and $\Phi(x)$ is a coset of $W_x$.
\end{lemma}

\begin{proof}
Let $W_x^0\ne1$ be the subgroup generated by the reflections that fix $x$. It is enough that $W_x=W_x^0$, because two elements of $\Phi(x)$ differ by an element of $W$ that fixes $x$. In the first case $W_x$ consists of the permutations that preserve the coordinates of $x$, and these are generated by transpositions. In the other cases $W_x^0$ is normalized by $W_x$, because $W$ fixes $Z$ pointwise, and by every $f\in\Phi(x)$. Suppose that $W_x^0\ne W$. Then $W_x^0$ is generated by one reflection for $W=S_3$. For ${}^2B_2$ and ${}^2G_2$, $f$ exchanges the two classes of reflections of the dihedral group $W$, so $W_x^0$ contains two reflections whose product is a rotation of order $4$, respectively $6$ or $2$. This leaves only $W_x^0\cong S_2\times S_2$ for ${}^2G_2$. In both cases $W_x^0$ is its own normalizer in $W$, so $W_x=W_x^0$.
\end{proof}

The proof shows that for ${}^2B_2$ the points of the deformed center are the only walls. In general the wall labels also involve the component groups $W_x/W_x^0$, as for disconnected centralizers \cite{LusztigDisc}, for instance for $\SL_4$ with even $n$. In the rest of the paper we assume the conclusion of the lemma (the \emph{standing assumption}). So there are two kinds of labels.

\begin{definition}\label{def:genlabels}\leavevmode
\begin{enumerate}
\item A \emph{torus label} is a triple $[i,O,\psi]$, where $O$ is an orbit of $W_i$ on $\overline T_i$ that contains no wall, and $\psi$ is an irreducible character of $\mathrm{Stab}\,O$, the stabilizer in $W_i$ of a point of $O$.
\item A \emph{wall label} is a pair $[x;\rho]$, where $x$ is a wall in $\T_\Lambda/Z$, up to $W$, and $\rho\in\Uch(\Phi(x))$. The labels at $x=0$ are the \emph{unipotent} labels, and $\one$ is the vacuum.
\end{enumerate}
\end{definition}

If the stabilizer of a point is trivial, we omit $\psi$. For a wall $y=wx$ we identify $\Uch(\Phi(y))$ with $\Uch(\Phi(x))$ by conjugation with $w$; the choice of $w$ does not matter, as $W_x$ acts trivially.

\begin{definition}\label{def:genmult}
The \emph{Deligne--Lusztig element} of a point $y\in\overline T_i$ is
\[
R_i(y)=\begin{cases}\eps_i\sum_\psi\psi(1)\,[i,O,\psi]&\text{if $y$ is not a wall and $O$ is its orbit,}\\[2pt]
\eps(\Phi(y))\sum_{\rho\in\Uch(\Phi(y))}m_\rho(f_i)\,[y;\rho]&\text{if $y$ is a wall.}\end{cases}
\]
Let $M_i[\lambda,y]$ be the multiplicity of the label $\lambda$ in $R_i(y)$, and put $R_f(wy)=R_i(y)$ for $f=wf_iw^{-1}$.
\end{definition}

At the origin the sign is $1$, and $R_i(0)=\sum_\rho m_\rho(f_i)\rho$. For $\SL_2$ with odd $n$ the origin is the only wall, $\Uch(WF)=\{\one,\St\}$, all other stabilizers are trivial, and these are the elements \eqref{eq:R}, with $c_x=[1,\pm x]$ and $d_y=[s,\pm y]$. For finite groups of Lie type the formula at the walls is due to Lusztig, with the same sign \cite[Thm.~4.23]{Lusztig}; for the labels with $\psi$ compare \cite[Prop.~5.1]{LusztigDisc}.

\begin{theorem}\label{thm:orth}
Let $y\in\overline T_i$ and $y'\in\overline T_j$. For the inner product in which the labels are orthonormal, $\big(R_i(y),R_j(y')\big)$ is $0$ if $i\ne j$, and the number of $h\in W_i$ with $hy=y'$ if $i=j$.
\end{theorem}

\begin{proof}
If $y$ is not a wall, the labels in $R_i(y)$ determine $i$ and the orbit of $y$, and $\sum_\psi\psi(1)^2$ is the order of the stabilizer of $y$ in $W_i$. Let $y$ be a wall. Then there is no common label unless $y'=wy$ for some $w\in W$. In this case the two signs agree, and by $(\dagger)$ the inner product is the number of $u\in W_y$ with $uf_iu^{-1}=w^{-1}f_jw$. This is $0$ if $i\neq j$. If $i=j$, then $u\mapsto wu$ is a bijection from these $u$ onto the $h\in W_i$ with $hy=y'$.
\end{proof}

\subsection{Levels and the uniform part}\label{sec:uniform}
\begin{definition}\label{def:genlevel}
A \emph{level} is a family $\mathbf q=(q_f)_{f\in WF}$ of nondegenerate quadratic forms on the groups $\overline T_f$ such that $q_f(y)=q_{f'}(y')$ whenever $R_f(y)$ and $R_{f'}(y')$ have a label in common. Let $g_f$ be the phase of the Gauss sum of $q_f$. The level is \emph{aligned} if $\eps_fg_f$ is the same for all $f$.
\end{definition}

We write $\langle\ ,\ \rangle_f$ for the bilinear form of $q_f$. By definition every label $\lambda$ has a \emph{twist} $\theta_\lambda$, the value $q_f(y)$ whenever $\lambda$ occurs in $R_f(y)$. As $R_{wfw^{-1}}(wy)=R_f(y)$ for $w\in W$, it is enough to give $q_i=q_{f_i}$ for each $i$, and the remaining condition is one at the walls, where two tori share labels. Put $T=\operatorname{diag}(\theta_\lambda)$. Not every coset has an aligned level (Sections~\ref{sec:SL2even} and~\ref{sec:suzeven}, Remark~\ref{rem:Xrank2}).

Let $U$ be the span of all elements $R_i(y)$ in the space with orthonormal basis the labels, the \emph{uniform} space. The matrix $S_u$ is defined as in \eqref{eq:SR}, by $S_u=0$ on $U^\perp$ and
\begin{equation}\label{eq:Su}
S_u\,R_i(y)=\frac{\eps_i}{|\overline T_i|^{1/2}}\sum_{y'\in\overline T_i}\langle y,y'\rangle_i^{-1}R_i(y')\qquad(y\in\overline T_i).
\end{equation}
So each torus contributes the pointed category $\cC(\overline T_i,q_i)$ with its Deligne--Lusztig sign. This is well defined: by Theorem~\ref{thm:orth} the only linear relations between the $R_i(y)$ are $R_i(hy)=R_i(y)$, $h\in W_i$, and $q_i$ is $W_i$-invariant. Let $P_i$ and $Q_i$ be the matrices \eqref{eq:pointed} of $(\overline T_i,q_i)$, so $P_i^2$ is $y\mapsto-y$ and $(P_iQ_i)^3=g_iP_i^2$.

\begin{theorem}\label{thm:uniform}
For every level, $S_u$ is symmetric and unitary on $U$, and $T$ preserves $U$ and $U^\perp$. On $U$ one has $(S_uT)^3=p\,S_u^2$ for a scalar $p$ if and only if the level is aligned, and then $p=\eps_ig_i$. As a matrix, $S_u=\sum_i\frac{\eps_i}{|W_i|}M_iP_iM_i^{\mathsf T}$ with $M_i=(M_i[\lambda,y])$ from Definition~\ref{def:genmult}.
\end{theorem}

\begin{proof}
By Theorem~\ref{thm:orth}, $M_i^{\mathsf T}M_j=0$ for $i\ne j$, and $M_i^{\mathsf T}M_i=\sum_{h\in W_i}\pi(h)$ with $\pi(h)$ the permutation matrix of $h$ on $\overline T_i$. This is $|W_i|$ times the projection onto the $W_i$-invariant functions, and $M_i\pi(h)=M_i$. So $\bigoplus_i|W_i|^{-1/2}M_i$ is a real isometry from $\bigoplus_i\C[\overline T_i]^{W_i}$ onto $U$. By \eqref{eq:Su} and the definition of the twists it carries $\eps_iP_i$ to $S_u$ and $Q_i$ to $T$. This gives the matrix of $S_u$ and the first claims, as $P_i$ is symmetric and unitary. The last one follows from $(\eps_iP_iQ_i)^3=\eps_ig_i(\eps_iP_i)^2$, because every $P_i^2$ is invertible.
\end{proof}

\begin{definition}\label{def:datum}
A \emph{datum of Lie type} for $(\Lambda,W,F,\mathbf q)$ is a pair $(S,T)$ with $T=\operatorname{diag}(\theta_\lambda)$ and
\begin{equation}\label{eq:SX}
S=S_u+X,\qquad X=X^{\mathsf T},\qquad X|_U=0 .
\end{equation}
\end{definition}

\begin{theorem}\label{thm:decouple}
Let $(S,T)$ be as in \eqref{eq:SX}.
\begin{enumerate}
\item $S$ is unitary with $(ST)^3=pS^2$ if and only if the level is aligned with $p=\eps_ig_i$, $X$ is unitary on $U^\perp$, and $(XT)^3=pX^2$ there.
\item In this case $S^2$ is a permutation matrix if and only if $X^2$ agrees on $U^\perp$ with a permutation $\pi$ of the labels such that $\pi R_i(y)=R_i(-y)$ for all $i$ and $y$. Every such $\pi$ fixes $\one$. If $U^\perp=0$, every aligned level satisfies the $\SL_2(\Z)$ relations.
\item The numbers $S_{\one\lambda}$ do not depend on $X$. They are
\begin{equation}\label{eq:gendim}
S_{\one\lambda}=\frac{\psi(1)}{|\mathrm{Stab}\,O|\;|\overline T_i|^{1/2}}\ \ (\lambda=[i,O,\psi]),\qquad
S_{\one\lambda}=\frac1{|W_x|}\sum_{f\in\Phi(x)}\frac{\eps_{W_x}(f)\,m_\rho(f)}{|\overline T_f|^{1/2}}\ \ (\lambda=[x;\rho]).
\end{equation}
\end{enumerate}
\end{theorem}

\begin{proof}
As the $M_i$ are real, $U$ has a real basis. So a symmetric matrix that vanishes on $U$ has image in $U^\perp$, and $S_uX=XS_u=0$. By Theorem~\ref{thm:uniform}, $T$ commutes with the orthogonal projection onto $U$. So $S^2=S_u^2+X^2$ and $(ST)^3=(S_uT)^3+(XT)^3$, and (1) follows from Theorem~\ref{thm:uniform}.

(2) By \eqref{eq:Su}, $S^2R_i(y)=S_u^2R_i(y)=R_i(-y)$. So if $S^2$ is a permutation, it is one of the permutations $\pi$, and $X^2=\pi$ on $U^\perp$. Conversely, each $\pi$ agrees with $S_u^2$ on $U$ and preserves $U^\perp$, so $S^2=\pi$ if $X^2=\pi$ on $U^\perp$. Such permutations exist. As $-1$ commutes with $W$ and $F$, the points $x$ and $-x$ have the same group $W_x$ and the same set $\Phi(x)$, so the map that sends $[x;\rho]$ to $[-x;\rho]$ and $[i,O,\psi]$ to $[i,-O,\bar\psi]$ is one of them.

(3) The class of $f_i$ has $|W|/|W_i|$ elements, so $\sum_i|W_i|^{-1}=1$. By Theorem~\ref{thm:orth} and $(\ddagger)$ the vector $\sum_i|W_i|^{-1}R_i(0)$ has norm $1$ and coefficient $1$ at $\one$. So it is $\one$, as $\one=\frac12(R_1(0)+R_s(0))$ for $\SL_2$. Hence every $\pi$ fixes $\one$, $X\one=0$, and by \eqref{eq:Su}
\[
S\one=\sum_i\frac{\eps_i}{|W_i|\,|\overline T_i|^{1/2}}\sum_{y\in\overline T_i}R_i(y)=\frac1{|W|}\sum_{f\in WF}\frac{\eps_f}{|\overline T_f|^{1/2}}\sum_{y\in\overline T_f}R_f(y).
\]
A torus label $[i,O,\psi]$ occurs in the middle sum only at the $|W_i|/|\mathrm{Stab}\,O|$ points of $O$, with coefficient $\eps_i\psi(1)$. A wall label $[x;\rho]$ occurs on the right at the pairs $(wfw^{-1},wx)$ with $f\in\Phi(x)$ and $wx$ one of the $|W|/|W_x|$ points of the orbit of $x$, with coefficient $\eps(\Phi(x))\,m_\rho(f)$, and $\eps(\Phi(x))\,\eps_f=\eps_{W_x}(f)$. This gives \eqref{eq:gendim}.
\end{proof}

So Deligne--Lusztig theory and the level fix $S$ on $U$, all dimensions and the central charge, while $X$ is a separate projective representation of $\SL_2(\Z)$ on $U^\perp$ with the same $p$. What couples the two is the integrality of the Verlinde coefficients. When $U^\perp=0$ there is no choice left. This happens in type $A$ whenever $Z=0$ (Theorem~\ref{thm:GLk} and Table~\ref{tab:blocks}).

For a finite group of Lie type the counterpart of $U^\perp$ is the space of class functions orthogonal to all Deligne--Lusztig characters. In relative rank one it comes from the cuspidal character sheaves \cite{DLM}, and $X$ takes the place of the part of the character table that they describe.

In our examples, up to a positive factor that depends only on $x$, the second formula in \eqref{eq:gendim} is the degree formula for the centralizer of $x$, as it should be in a Jordan decomposition. For $F=\pm\eps$ on $\Lambda=I\otimes Y$, $Y$ a root lattice, the degree polynomials are read at $q=\eps>1$. They are products of a positive constant, a power of $q$ and cyclotomic polynomials \cite{Carter}, so all $S_{\one\lambda}$ are positive. For relative rank one see Corollary~\ref{cor:rankonedims}.

\subsection{The level \texorpdfstring{$k$}{k}}\label{sec:symplectic}
For a simply connected simple compact group there is one level for each integer $k$. Here too one formula gives a level $k$ on all tori, if it is trivial on $Z$ and $k$ is prime to their orders. There can be further aligned levels (Section~\ref{sec:reelevels}). Let $Y$ be the root lattice of a simply laced root system, with its even form $(\ ,\ )$ and its Weyl group $W$, and let $\Lambda=I\otimes Y$ and $F=\pm\eps$. For $Y=A_{r-1}$ this is $\SL_r$ if $F=\eps$, and $\SU_r$ if $F=-\eps$. Fix a basis $e_1,e_2$ of $I$, and write a point of $\Lambda\otimes\R$ as a pair $x=(x_1,x_2)$ with $x_1,x_2\in Y\otimes\R$, which stands for $e_1\otimes x_1+e_2\otimes x_2$. If $x$ represents a point of $\T_\Lambda$ that is fixed by $f\in WF$, then $fx=x+\lambda$ with $\lambda\in\Lambda$, and we put
\begin{equation}\label{eq:levelk}
q_f(x)=\e\Big(\tfrac12\big((x_1,\lambda_2)-(x_2,\lambda_1)+(\lambda_1,\lambda_2)\big)\Big).
\end{equation}

\begin{theorem}[The level $k$]\label{thm:levelk}
Let $Z$ be the full deformed center, and let $K=\Q(\eps)$.
\begin{enumerate}
\item The number $q_f(x)$ depends only on $f$ and on the point of $\T_\Lambda$, and $q_f$ is a quadratic form on $T_f$. On $Z$ it has the values $\pm1$, and it is $1$ there if $|Z|$ is odd.
\item Suppose that $q_f=1$ on $Z$ for all $f$, and let $k$ be prime to $\prod_f|T_f|$. Then the forms $q_f^k$ on the groups $\overline T_f$ are a level, which we call the ``level $k$''.
\item For $\SL_2$, $\SL_3$ and $\SU_3$, that is, for $Y=A_1$ and $Y=A_2$, the level $k$ is aligned if and only if $\chi_K(k)=-1$.
\end{enumerate}
\end{theorem}

For $\SL_2$ and $I=\Z[\eps]$ this is the level \eqref{eq:SL2k}. For the groups in (3) exactly half of the $k$ in (2) give aligned levels. We expect (3) for every $Y$ (Conjecture~\ref{conj:aligned}).

\subsubsection*{Why this is a level} Let $G$ be the simply connected compact group with root lattice $Y$. A point of $\T_\Lambda$ up to $W$ is a flat $G$-connection on a two-torus, on which $\pm\eps$ acts as a mapping class, and a point of $T_f$ gives a flat connection on its mapping torus. Up to orientation, the exponent in \eqref{eq:levelk} is its Chern--Simons invariant, and $q_f(x)^k$ is its weight in Chern--Simons theory at level $k$ \cite{Jeffrey}. This is the reason for the condition at the walls: the invariant does not change along a path of flat connections, and if a reflection $s$ fixes $x$, there is such a path between the connections for $f$ and $sf$.

\subsubsection*{The general form} The next two propositions also cover $\GL_r$, $\mathrm U_r$ and the Suzuki and Ree groups.

Let $\omega:\Lambda\times\Lambda\to\Z$ be a nondegenerate alternating form that is invariant under $W$ and $F$ and satisfies $\omega(\kappa x,y)=\omega(x,\sigma(\kappa)y)$ for $\kappa\in K$. Let $\Lambda^\sharp=\{x\in V:\omega(x,\Lambda)\subset\Z\}$. A \emph{theta characteristic} is a function $Q_0:\Lambda\to\Z/2$, invariant under $W$ and $F$, with
\[
Q_0(\lambda+\mu)=Q_0(\lambda)+Q_0(\mu)+\omega(\lambda,\mu)\bmod2 .
\]
For a reflection $s\in W$ put $\Lambda_s=\Lambda\cap(s-1)V$.

\begin{proposition}\label{prop:linking}
Let $Q_0$ be a theta characteristic that vanishes on $\Lambda_s$ for every reflection $s\in W$. For $f\in WF$ and $x\in T_f$ with a lift $\tilde x\in V$ and $\lambda=(f-1)\tilde x\in\Lambda$, put
\begin{equation}\label{eq:canonical}
q_f(x)=\e\big(\tfrac12\,\omega(\tilde x,\lambda)+\tfrac12\,Q_0(\lambda)\big).
\end{equation}
This is a well-defined quadratic form on $T_f$ with bilinear form $\langle x,y\rangle_f=\e\big(\omega(\tilde x,(f-1)\tilde y)\big)$ and radical $T_f\cap(\Lambda^\sharp/\Lambda)$. If the radical is $Z$ and $q_f=1$ on $Z$ for all $f$, then $(q_f)$ is a level, and so is $(q_f^k)$ for every $k$ prime to $\prod_f|T_f|$.
\end{proposition}

\begin{proof}
Let $\mu\in\Lambda$. As $f$ preserves $\omega$ and $Q_0$, replacing $\tilde x$ by $\tilde x+\mu$ changes $\omega(\tilde x,\lambda)$ by the integer $\omega(\mu,f\mu)+\omega(\mu,\lambda)-\omega(\lambda,f\mu)$. Modulo $2$ this is also the change of $Q_0(\lambda)$, so $q_f(x)$ does not change.

Expanding $\omega\big((f-1)\tilde x,(f-1)\tilde y\big)$ gives $\omega(\tilde y,(f-1)\tilde x)-\omega(\tilde x,(f-1)\tilde y)$, an integer. So $\langle\ ,\ \rangle_f$ is symmetric, and with the rule for $Q_0$ one finds $q_f(x+y)=q_f(x)q_f(y)\langle x,y\rangle_f$. As $y$ runs over $T_f$ and its lifts, $(f-1)\tilde y$ runs over $\Lambda$, which gives the radical. Clearly $q_{wfw^{-1}}(wx)=q_f(x)$ for $w\in W$. So if the radical is $Z$ and $q_f=1$ on $Z$ for all $f$, it is enough to compare $f$ and $sf$ at a wall $x$, where $fx=x$ and $s$ is a reflection with $sx=x$, because $\Phi(x)$ is a coset of $W_x$, which is generated by such reflections. Put $\nu=s\tilde x-\tilde x\in\Lambda_s$. Then $\omega(\tilde x,s\tilde x)=0$, since $s$ preserves $\omega$ and $s^2=1$, and $(sf-1)\tilde x=s\lambda+\nu$ with $s\nu=-\nu$. Inserting this, the exponents of $q_{sf}(x)$ and $q_f(x)$ differ by $\frac12Q_0(\nu)=0$.
\end{proof}

\begin{proposition}\label{thm:canonical}
Let $\mathbf q=(q_f)$ be a level as in Proposition~\ref{prop:linking} whose Gauss phase $g_f$ is the same for all $f\in WF$. If $k$ is prime to $\prod_f|T_f|$, the level $\mathbf q^k$ is aligned if and only if $\chi_K(k)=-1$.
\end{proposition}

\begin{proof}
The adjoint of $f-1$ for $\omega$ is $f^{-1}-1$, so $\sigma(\det_K(f-1))=\det_K(f^{-1}-1)=\pm\det_K(f-1)/\det_Kf$ with a sign that depends only on $\dim_KV$, and $\sigma(\det_Kf)=1/\det_Kf$. So $|T_f|=\det_K(f-1)^2/|\det_Kf|$. As $\det_Kf=\eps_f\eps_{f'}\det_Kf'$ for $f,f'\in WF$,
\[
\big(|T_f|/|T_{f'}|\big)^{1/2}=\pm\kappa,\qquad\kappa=\frac{\det_K(f-1)}{\det_K(f'-1)},\qquad\sigma(\kappa)=\eps_f\eps_{f'}\,\kappa .
\]
The automorphism $\sigma_k$ takes the Gauss sum of $q_f$ to that of $q_f^k$. Since $g_f=g_{f'}$, the quotient of the Gauss sums for $f$ and $f'$ is $\pm\kappa$, and $\sigma_k$ multiplies it by $1$ if $\eps_f=\eps_{f'}$ and by $\chi_K(k)$ otherwise. So $g_f(\mathbf q^k)=\chi_K(k)\,g_{f'}(\mathbf q^k)$ if $\eps_f\ne\eps_{f'}$, and the claim follows. If $k$ is even, all $|T_f|$ are odd, and all these numbers lie in a cyclotomic field of odd conductor, on which $\sigma_k$ is defined.
\end{proof}

\begin{proof}[Proof of Theorem~\ref{thm:levelk}]
Let $\omega_I$ be the unimodular alternating form of $I$ with $\omega_I(e_1,e_2)=1$, and put
\[
\omega=\omega_I\otimes(\ ,\ ),\qquad Q_0(e_1\otimes y_1+e_2\otimes y_2)=(y_1,y_2)\bmod2 .
\]
Then $\omega(x,\lambda)=(x_1,\lambda_2)-(x_2,\lambda_1)$, so \eqref{eq:levelk} is \eqref{eq:canonical}. We check the hypotheses. First, $\omega_I(\eps x,y)=\omega_I(x,\sigma(\eps)y)$, because $\sigma(\eps)=\eps^{-1}$ and $\eps$ has determinant $1$ on $I$. As $(y,y)$ is even, $Q_0$ does not change if $y_2$ is replaced by $y_2+y_1$ or $(y_1,y_2)$ by $(-y_2,y_1)$. So it does not depend on the basis, it is invariant under $W$ and $F$, and it refines $\omega$. For the reflection $s$ in a root $\alpha$, $\Lambda_s=I\otimes\alpha$, and $Q_0(ae_1\otimes\alpha+be_2\otimes\alpha)=2ab$ is even. Let $Y^*$ be the dual lattice of $Y$, so $\Lambda^\sharp=I\otimes Y^*$. A point $z$ of $\T_\Lambda$ is fixed by $W$ if and only if $(\tilde z,\alpha)\in I$ for all roots $\alpha$, that is, $\tilde z\in\Lambda^\sharp$. So $T_f\cap\Lambda^\sharp/\Lambda=Z$ for all $f$. On $Z$ the bilinear form is trivial and $q_f(-z)=q_f(z)$, so $q_f$ is a homomorphism with values $\pm1$ there, trivial if $|Z|$ is odd. This proves (1) and (2).

For (3) it is enough, by Proposition~\ref{thm:canonical}, that at $k=1$ all $g_f$ agree. We use Milgram's formula \cite{MilnorHusemoller}: if $\beta$ is the bilinear form of an even lattice of signature $0$, the Gauss sum of $x\mapsto\e(\frac12\beta(x,x))$ on its discriminant group $D$ is positive. If this form is $1$ on a subgroup $Z\subset D$, the same holds for $Z^\perp/Z$. The signature is $0$ below, because the two embeddings of $K$ split $V\otimes\R$ into two subspaces that are isotropic for $\omega$ and stable under $W$ and $F$.

We first compare $F$ with $wF$, where $w$ is the Coxeter element $-1$ for $Y=A_1$ and $(123)$ for $Y=A_2$. In both cases $(1-w)Y^*=Y$, so $(1-w)^{-1}\Lambda=\Lambda^\sharp$ and the form $B(x,y)=\omega(x,(1-w)^{-1}y)$ is integral on $\Lambda$. It is invariant under $w$ and $F$. As $(1-w)^{-1}+(1-w^{-1})^{-1}=1$, one has $B(x,y)-B(y,x)=\omega(x,y)$. So $B(\lambda,\lambda)$ modulo $2$ satisfies the same rule as $Q_0(\lambda)$, and both vanish on the vectors $e_i\otimes y$, so they are equal. Let $f$ be $F$ or $wF$, let $x\in T_f$ and $\lambda=(f-1)x$. Expanding $B(\lambda,\lambda)$ gives $2B(x,\lambda)=\omega(x,\lambda)-B(\lambda,\lambda)$, so $q_f(x)=\e(B(x,\lambda))$.

Now take the even lattice $\Lambda$ with
\[
\beta(x,x)=2B\big(x,(wF-1)x\big),\qquad\text{that is,}\qquad\beta(x,y)=B\big(x,(1-F^{-1})(wF-1)y\big).
\]
Its discriminant group $D=\{x:(F-1)(wF-1)x\in\Lambda\}/\Lambda$ has the order $|T_F||T_{wF}|$. It contains $T_F$ and $T_{wF}$, which are orthogonal and meet in $T_F\cap\Lambda^\sharp/\Lambda=Z$. So $T_F+T_{wF}=Z^\perp$. On $T_{wF}$ one has $\e(\frac12\beta(x,x))=q_{wF}(x)$. On $T_F$, where $(wF-1)x=w\lambda-(1-w)x$, it is $\e(B(x,\lambda)-\omega(x,\lambda))=q_F(x)^{-1}$, because $q_F(x)^2=\e(\omega(x,\lambda))$. Hence $g_F^{-1}g_{wF}=1$.

For $Y=A_1$ there are no other classes, and for $Y=A_2$ only the class of $(12)F$ is left. Let $\tau$ be the trace of $F$ on $I$. The points of $T_{(12)F}$ are $(y,Fy,-y-Fy)$ with $F^2y=y$, and those of $T_{wF}$ are $(x,Fx,F^2x)$ with $(1+F+F^2)x=0$. As $F^2=\tau F-1$, \eqref{eq:levelk} gives
\[
q_{(12)F}=\e\big((\tau+1)\,\omega_I(y,Fy)\big),\qquad q_{wF}=\e\big({-}(\tau+1)\,\omega_I(x,Fx)\big).
\]
Now take the even lattice $I$ with $\beta(x,x)=2(\tau+1)\omega_I(x,Fx)$. Its discriminant group is $\{x:(\tau+1)(F^2-1)x\in I\}/I$, of order $(\tau+1)^2|T_{(12)F}|$. As $1+F+F^2=(\tau+1)F$, it contains both tori, which are orthogonal and meet in $\{x:Fx=x,\,3x=0\}=Z$. So $g_{(12)F}\,g_{wF}^{-1}=1$ as before.
\end{proof}

\subsection{Notation and Galois conjugates}\label{sec:notn}\label{sec:galois}
As for $\SL_2$, we write $\mathbf G(\eps,I)_k$, for instance $\SU_r(\eps,I)_k$, for the data at the level $k$, and $k$ is then always prime to the orders of the tori. We omit $I$ if $I=\Z[\eps]$, and $k$ if a statement does not depend on it. The basis in \eqref{eq:levelk} matters only through its orientation, and the other orientation replaces $k$ by $-k$. We choose it with the orientation of $\eps,1$, which is the basis for $I=\Z[\eps]$. For $\GL_r$ and $\mathrm U_r$ the level $k$ is defined in Section~\ref{sec:higher} (for $r=2$ it differs from the levels in Theorem~\ref{thm:GLmod}(3)), and for the Suzuki and Ree groups in Proposition~\ref{prop:twisted}.

If $\chi_K(l)=1$, then $\sigma_l$ maps $T$ and, up to a common sign, $S_u$ at the level $k$ to those at the level $kl$, by the proof of Proposition~\ref{thm:canonical}. So if a block $X$ gives modular data at one aligned level $k$, there is one at every aligned level $k'$. These data have the same rank, dimensions and fusion coefficients, while $T$ and the central charge depend on $k$.

\subsection{A uniform Clebsch--Gordan rule}\label{sec:uniformCG}
Assume now that $S=S_u+X$ is symmetric and unitary and that $S_{\one\lambda}\ne0$ for all $\lambda$. Let $\otimes$ be the Verlinde product, whose characters are $\chi_\lambda(Y)=(SY)_\lambda/S_{\one\lambda}$. The products of all Deligne--Lusztig elements have the shape of Theorem~\ref{thm:CG}: an orbit sum, and one correction for each wall.

Let $x$ be a wall. A point $wx$ lies on $\overline T_i$ if and only if $w^{-1}f_iw\in\Phi(x)$, so $w\mapsto w^{-1}f_iw$ identifies the $W_i$-orbits in $Wx\cap\overline T_i$ with the $W_x$-classes in $\Phi(x)$ that are $W$-conjugate to $f_i$. In higher rank there can be several, and one has to sum over them. Here we restrict to relative rank one and to $\GL_2$, $\mathrm U_2$ and $\SL_3$, where there is at most one such orbit, $W_ix_i$. Indeed, either $W_x=W$, or $\Phi(x)$ consists of two $W_x$-classes with different signs $\eps_f$. Let $H_i^x$ be the stabilizer of $x_i$ in $W_i$, and for $\theta\in\overline T_i$ put
\[
\phi_i^x(\theta)=\sum_{y\in W_ix_i}\langle\theta,y\rangle_i^{-1},\qquad\Omega_i^x=\frac1{|H_i^x|}\sum_{\theta\in\overline T_i}\langle\theta,x_i\rangle_i\,R_i(\theta).
\]
If the orbit of $x$ does not meet $\overline T_i$, both are $0$. At the origin $\phi_i^0=1$ and $\Omega_i^0=|W_i|^{-1}\sum_\theta R_i(\theta)$, so $\Omega=\Omega_1^0-\Omega_s^0$ in Theorem~\ref{thm:CG}.

\begin{theorem}[Clebsch--Gordan]\label{thm:uniformCG}
In relative rank one, and for $\GL_2$, $\mathrm U_2$ and $\SL_3$, let $\theta\in\overline T_i$ and $\theta'\in\overline T_j$. Then
\[
R_i(\theta)\otimes R_j(\theta')=\delta_{ij}\sum_{v\in W_i}R_i(\theta+v\theta')+\sum_{x\text{ wall}}\phi_i^x(\theta)\,\phi_j^x(\theta')\Big(\sum_l\hat c^{\,x}_{ijl}\,\Omega_l^x+\mathcal K_{ij}^x\Big),
\]
where $x$ runs over the walls up to $W$, the vector $\mathcal K_{ij}^x\in U^\perp$ is $0$ if the labels at $x$ are uniform, and
\[
\hat c^{\,x}_{ijl}=\frac{\eps_i\eps_j\eps_l}{(|\overline T_i||\overline T_j||\overline T_l|)^{1/2}}\sum_{\lambda=[x;\rho]}\frac{M_i[\lambda,x_i]\,M_j[\lambda,x_j]\,M_l[\lambda,x_l]}{S_{\one\lambda}}-\delta_{ijl}\frac{|H_i^x|^2}{|\overline T_i|}.
\]
\end{theorem}

\begin{proof}
Let $\lambda$ be a label at a point $x$, where for a torus label $[i,O,\psi]$ we also write $W_ix_i$ for $O$, and put $\kappa_i(\lambda)=\eps_i|\overline T_i|^{-1/2}M_i[\lambda,x_i]/S_{\one\lambda}$. By \eqref{eq:Su},
\[
\big(SR_i(\theta)\big)_\lambda=\frac{\eps_i}{|\overline T_i|^{1/2}}\sum_{y\in\overline T_i}M_i[\lambda,y]\,\langle\theta,y\rangle_i^{-1}.
\]
So $\chi_\lambda(R_i(\theta))=\kappa_i(\lambda)\phi_i^x(\theta)$, because $M_i[\lambda,y]$ is $M_i[\lambda,x_i]$ on $W_ix_i$ and $0$ elsewhere. Moreover
\[
\sum_{v\in W_i}\phi_i^x(\theta+v\theta')=\sum_{y\in W_ix_i}\langle\theta,y\rangle_i^{-1}\sum_{v\in W_i}\langle\theta',v^{-1}y\rangle_i^{-1}=|H_i^x|\,\phi_i^x(\theta)\phi_i^x(\theta'),
\]
because the inner sum is $|H_i^x|\phi_i^x(\theta')$ for every $y$.

The characters $\chi_\lambda$ separate elements, so we compare them. By these two formulas, the left side of the rule minus the orbit sum has at $\lambda$ the character $\big(\kappa_i\kappa_j-\delta_{ij}|H_i^x|\kappa_i\big)(\lambda)\,\phi_i^x(\theta)\phi_j^x(\theta')$. For a torus label $\lambda=[i,O,\psi]$, \eqref{eq:gendim} gives $\kappa_i(\lambda)=|H_i^x|$, and $\kappa_j(\lambda)=0$ for $j\ne i$, so this vanishes. So the correction is $\sum_x\phi_i^x(\theta)\phi_j^x(\theta')\,S^{-1}G^x_{ij}$, where
\[
G^x_{ij}=\sum_{\lambda=[x;\rho]}\big(\kappa_i\kappa_j-\delta_{ij}|H_i^x|\kappa_i\big)(\lambda)\,S_{\one\lambda}\,\lambda .
\]
It remains to apply $S^{-1}$. As $S$ is symmetric and unitary, $S^{-1}=\overline S$, and the conjugate of \eqref{eq:Su} gives $S^{-1}R_l(x_l)=\eps_l|\overline T_l|^{-1/2}|H_l^x|\,\Omega_l^x$. The part of $U$ on the labels at $x$ has the orthogonal basis $R_l(x_l)$, with $\|R_l(x_l)\|^2=|H_l^x|$ by Theorem~\ref{thm:orth}. So
\[
S^{-1}\pi_UG^x_{ij}=\sum_l\frac{\eps_l}{|\overline T_l|^{1/2}}\big(G^x_{ij},R_l(x_l)\big)\,\Omega_l^x ,
\]
where $\pi_U$ is the orthogonal projection onto $U$. Expanding the inner product gives $\hat c^{\,x}_{ijl}$; for the $\delta$-term use $\sum_\lambda M_i[\lambda,x_i]M_l[\lambda,x_l]=\delta_{il}|H_i^x|$. The rest is $\mathcal K^x_{ij}=S^{-1}\pi_{U^\perp}G^x_{ij}$. It lies in $U^\perp$, because $S$ preserves $U^\perp$, and it is $0$ if the labels at $x$ lie in $U$.
\end{proof}

If a wall $x$ carries only two labels, it lies on two tori $\overline T_+$ and $\overline T_-$, of signs $1$ and $-1$, and \eqref{eq:gendim} gives $\hat c^{\,x}_{ijl}=4\eps_i\eps_j\eps_l/(|\overline T_-|-|\overline T_+|)$. For $\SL_2$ with odd $n$ this is $\eps_i\eps_j\eps_l$, and one gets Theorem~\ref{thm:CG}.

\subsection{\texorpdfstring{The block $X$}{The block X}}\label{sec:X}
The uniform part leaves a finite problem: find a symmetric unitary $X$ on $U^\perp$ with $(XT)^3=pX^2$, with a square as in Theorem~\ref{thm:decouple}, that makes the Verlinde coefficients non-negative integers. Under the standing assumption $U^\perp$ is spanned by two kinds of vectors. The first are the \emph{contrasts} $\sum_\psi\psi(a)[i,O,\psi]$, for a torus orbit $O$ and an element $a\neq1$ of the stabilizer of a point of $O$. They lie in $U^\perp$ because $\sum_\psi\psi(a)\psi(1)=0$. The second are the combinations of wall labels that are orthogonal to all $R_l(x_l)$, the \emph{non-uniform almost characters}. In relative rank one these are combinations of cuspidal unipotent labels. For the data of Table~\ref{tab:blocks}, $X$ is a direct sum of small blocks, and each block is a scalar multiple of a matrix of one of two kinds:
\begin{itemize}
\item the Fourier matrix of a cyclic group $\Z/a$, $a\ge1$, that is, the matrix $P$ of \eqref{eq:pointed};
\item the $S$-matrix of a double $D^\eta(\Z/a)$ twisted by a $3$-cocycle $\eta$, restricted to the complement $V_a^\eta$ of the vector $\sum_\chi(0,\chi)$, which $S$ and $T$ fix. Here $(h,\chi)$, $h\in\Z/a$, are the labels of the double, and $\dim V_a^\eta=a^2-1$.
\end{itemize}
The relation is then a comparison of scalars: if $(S'T')^3=gS'^2$, then $X=\zeta S'$ and $tT'$ satisfy
\begin{equation}\label{eq:scalars}
(X\,tT')^3=\zeta t^3g\,X^2 .
\end{equation}
In relative rank one there is such a block at every level $k$ with $\chi_K(k)=-1$ (Theorem~\ref{thm:rankone}).

\section{Relative rank one}\label{sec:rankone}

The finite groups of Lie type with a $BN$-pair of rank one are $\SL_2(q)$, $\SU_3(q)$, the Suzuki groups ${}^2B_2(q)$ \cite{SuzukiGroups} and the Ree groups ${}^2G_2(q)$ \cite{Ree}, up to isogeny. In this section we list their tori and unipotent labels and state the main theorem. The inputs $(\Lambda,W,F)$ are given in Sections~\ref{sec:SL2odd}, \ref{sec:SU3} and~\ref{sec:suz}.

Throughout, $q=\eps$. For ${}^2B_2$ put $r=\sqrt{2q}$ and $N=(q+1)/r$, and for ${}^2G_2$ put $r=\sqrt{3q}$ and $m=(q+1)/r$; the units $\eps$ allowed there are those for which $r$ lies in $K$ and $N$, respectively $m$, is an integer (Section~\ref{sec:suz}). The coset $WF$ has one \emph{split} class $C_0$, with $\eps_{C_0}=1$. Its other classes $C_1,C_3,\dots$, numbered as in Sections~\ref{sec:SU3datum} and~\ref{sec:twistedlattice}, have $\eps_C=-1$, and we call them the \emph{Coxeter} classes. Table~\ref{tab:cosets} has one row for each class; for $\SL_2$, $C_0$ and $C_1$ are the classes of $T_1$ and $T_s$. The unipotent labels are $\one$, $\St$ and the cuspidal ones, which are written $\Sigma$ with indices \cite{GeckMalleFourier,LusztigCox,MalleImp}; for ${}^2G_2$, $\Sigma_{kl}$ occurs in $R_{C_k}(0)$ with multiplicity $-1$ and in $R_{C_l}(0)$ with multiplicity $1$, where $C_7=C_5$ and $C_9=C_3$. The elements $R_C(0)$ span a space of codimension $0$, $0$, $1$, $4$ in the span of these labels.

\begin{table}[ht]
\centering\small\renewcommand{\arraystretch}{1.1}
\begin{tabular}{llclll}
\toprule
group & $C$ & $|W_C|$ & $P_C$ & $|T_C|$ & $R_C(0)$\\
\midrule
$\SL_2$ & $C_0$ & $2$ & $q-1$ & $n$ & $\one+\St$\\
 & $C_1$ & $2$ & $q+1$ & $n+4$ & $\one-\St$\\[2pt]
$\SU_3$ & $C_0$ & $2$ & $q^2-1$ & $n(n+4)$ & $\one+\St$\\
 & $C_1$ & $3$ & $q^2-q+1$ & $(n+1)^2$ & $\one-\St-\Sigma$\\
 & $C_3$ & $6$ & $(q+1)^2$ & $(n+4)^2$ & $\one-\St+2\Sigma$\\[2pt]
${}^2B_2$ & $C_0$ & $2$ & $q-1$ & $2N^2-4$ & $\one+\St$\\
 & $C_1$ & $4$ & $q-r+1$ & $2(N-1)^2$ & $\one-\St-\Sigma_1-\Sigma_2$\\
 & $C_3$ & $4$ & $q+r+1$ & $2(N+1)^2$ & $\one-\St+\Sigma_1+\Sigma_2$\\[2pt]
${}^2G_2$ & $C_0$ & $2$ & $q-1$ & $3m^2-4$ & $\one+\St$\\
 & $C_1$ & $6$ & $q-r+1$ & $3(m-1)^2$ & $\one-\St-\Sigma_{13}-\Sigma_{19}-\Sigma_{15}-\Sigma_{17}$\\
 & $C_3$ & $6$ & $q+1$ & $3m^2$ & $\one-\St+\Sigma_{13}+\Sigma_{19}-\Sigma_{35}-\Sigma_{37}$\\
 & $C_5$ & $6$ & $q+r+1$ & $3(m+1)^2$ & $\one-\St+\Sigma_{15}+\Sigma_{17}+\Sigma_{35}+\Sigma_{37}$\\
\bottomrule
\end{tabular}
\caption{The tori and the unipotent labels in relative rank one. The degree polynomial $P_C$ is $\sqrt{q\,|T_C|}$, and $q\sqrt{|T_C|}$ for $\SU_3$.}\label{tab:cosets}\label{tab:unip}
\end{table}

\begin{corollary}\label{cor:rankonedims}
Let $|G|'=|G|/\St(1)$, that is, $q^2-1$, $(q^2-1)(q^3+1)$, $(q-1)(q^2+1)$, $(q-1)(q^3+1)$ in the four cases. Then $S_{\one\one}^{-1}=|G|'\,|\overline T_C|^{1/2}/P_C$ for every class $C$. The dimension $S_{\one\lambda}/S_{\one\one}$ of a torus label $[C,O,\psi]$ is $\psi(1)\,|G|'/\big(P_C\,|\mathrm{Stab}\,O|\big)$, and that of a unipotent label is the degree of the unipotent character of the finite group, read at $q=\eps$ (Theorem~\ref{thm:S} and Tables~\ref{tab:su3}, \ref{tab:suzlabels}, \ref{tab:reelabels}).
\end{corollary}

\begin{proof}
By Table~\ref{tab:cosets}, $\kappa=P_C/|\overline T_C|^{1/2}$ does not depend on $C$. So at the origin the second formula in \eqref{eq:gendim} is $\kappa/|G|'$ times the Deligne--Lusztig degree formula $|W|^{-1}\sum_{f}\eps_fm_\rho(f)\,|G|'/P_f$ \cite{Carter,DL}. This is an identity of polynomials in $\sqrt q$, so it holds at the specialized value. For $\rho=\one$ the degree is $1$, and the first formula in \eqref{eq:gendim} gives the torus labels.
\end{proof}

\begin{theorem}[Relative rank one]\label{thm:rankone}
The following data are modular data, where $k$ is always prime to the orders of the tori.
\begin{enumerate}
\item $\SL_2(\eps,I)$ for odd $n$, every lattice and every aligned level (Theorem~\ref{thm:CG}), and $\SL_2(\eps,I)_k$ for $4\mid n$, every lattice with a level $k$ and every $k$ with $\chi_K(k)=-1$ (Theorem~\ref{thm:evencond}).
\item $\SU_3(\eps,I)_k$ for every $n\ge1$, every lattice and every $k$ with $\chi_K(k)=-1$ (Theorem~\ref{thm:su3}).
\item ${}^2B_2(\eps)_k$ for every odd $N\ge3$ and ${}^2G_2(\eps)_k$ for every $m\ge2$, and every $k$ with $\chi_K(k)=-1$ (Theorem~\ref{thm:twisted}).
\end{enumerate}
\end{theorem}

\begin{table}[ht]
\centering\small\setlength{\tabcolsep}{4.4pt}\renewcommand{\arraystretch}{1.2}
\begin{tabular}{lllllll}
\toprule
group & parameter & $|Z|$ & rank & $\dim U^\perp$ & blocks of $X$ & $p$\\
\midrule
$\SL_2$ & $n$ odd & $1$ & $n+3$ & $0$ & --- & $g_1$\\
 & $4\mid n$ & $2$ & $\frac n2+5$ & $2$ & Fourier matrix of $\Z/2$ & $g_1$\\
 & & $4$ & $\frac n4+6$ & $3$ & three scalars & $g_1$\\
$\SU_3$ & $n\not\equiv2\pmod3$ & $1$ & $n^2+5n+8$ & $0$ & --- & $-\Jac{n+4}3$\\
 & $n\equiv2\pmod3$ & $3$ & $\frac13(n^2+5n+34)$ & $6$ & Fourier matrix of $\Z/3$, twice & $ui$\\
 & & $9$ & $\frac19(n^2+5n+112)$ & $8$ & identity & $1$\\
${}^2B_2$ & $N$ odd & $2$ & $N^2+13$ & $9$ & $V_2^\eta$, three times & $\pm i$\\
${}^2G_2$ & $m$ odd & $1$ & $3m^2+17$ & $12$ & $V_2^\eta$, $V_3$, a scalar & $\pm i$\\
 & $m$ even & $1$ & $3m^2+18$ & $12$ & $V_2^\eta$, $V_3$, a scalar & $\pm i$\\
\bottomrule
\end{tabular}
\caption{The data of Theorem~\ref{thm:rankone}. The blocks of $X$ are given up to a scalar (Section~\ref{sec:X}); $V_3$ is the case $\eta=1$. For $g_1$ and $u$ see Theorems~\ref{thm:S} and~\ref{thm:su3}.}\label{tab:blocks}
\end{table}

In all these cases the level $k$ is aligned if and only if $\chi_K(k)=-1$ (Theorem~\ref{thm:levelk} and Proposition~\ref{prop:twisted}). For $\SL_2$ with $n\equiv2\pmod4$ and for ${}^2B_2$ with even $N$ there is no aligned level. There one gets super-modular data and their minimal modular extensions (Sections~\ref{sec:SL2even} and~\ref{sec:suzeven}). Other aligned levels and larger lattices are the subject of Section~\ref{sec:reelevels}.

\subsubsection*{The proofs} The $\SL_2(\Z)$ relations follow from Theorem~\ref{thm:decouple} and \eqref{eq:scalars}. For $\SL_2$ the integrality is Theorems~\ref{thm:CG} and~\ref{thm:evencond}. For the other groups its proof follows one pattern. As in the proof of Theorem~\ref{thm:uniformCG}, a fusion coefficient is the sum of an orbit count, of a contribution of each wall, and of a sum over the few columns that meet $X$. For each of the finitely many types of triples of labels this is, apart from the orbit count, a polynomial in the parameter divided by a product of orders of stabilizers. So only the primes $2$ and $3$ matter, and congruences show that the numerators are divisible by $9$ for $\SU_3$, by $16$ for ${}^2B_2$, and by $8$ and $27$ for ${}^2G_2$, where these occur. For non-negativity it is then enough that the value is greater than $-1$. Either the contribution of the walls dominates, or, as often for $\SU_3$, the negative terms are matched with positive ones. These computations are long but elementary, and they need no computer. We omit them, also for $\SL_3$ and for Theorem~\ref{thm:suzeven}.

\section{\texorpdfstring{$\SL_2$ for even $n$, and $\GL_2$}{SL2 for even n, and GL2}}\label{sec:even}

For even $n$ the two tori of $\SL_2$ share $2$-torsion, and the theory bifurcates as the character theory of $\SL_2(\F_q)$ does with the parity of $q$.

\subsection{\texorpdfstring{$\SL_2$ for $4\mid n$}{SL2 for 4 | n}}\label{sec:SL2four}
Let $n$ be even. The deformed center $Z$ consists of the points of order at most $2$ that $\eps$ fixes, and $|Z|$ is $2$ or $4$, as $\eps$ is unipotent on $I/2I$. For $I=\Z[\eps]$ there is one such point $x_0\ne0$. By \eqref{eq:levelk} the level $k$ is still given by \eqref{eq:SL2k}, and it is $1$ at $x_0$ if and only if $4\mid n$.

Let $4\mid n$, and let $I$ be any lattice with a level $k$, that is, the forms \eqref{eq:levelk} are $1$ on $Z$. A point of order $2$ on $\overline T_1=A_1/Z$ or $\overline T_s=A_{(2)}/Z$ is fixed by $-1$, but it is not a wall, because it lifts to a point $x\neq-x$ of $\T$. So it carries two labels, for the two characters of its stabilizer $\{\pm1\}$. The other labels are $\one$, $\St$, $c_x$ and $d_y$ as before. If $|Z|=2$, the $2$-parts of the tori are cyclic of order at least $4$, so there is always a level $k$, and each quotient has one point of order $2$: $x_1$ with the labels $c_\pm$, where $R_1(x_1)=c_++c_-$, and $y_1$ with the labels $d_\pm$, where $R_s(y_1)=-d_+-d_-$. If $|Z|=4$, then $\delta=\frac12(\eps-1)$ preserves $I$, and the level $k$ is $(-1)^{\omega_I(v,\delta v)}$ at $\frac12v$. So $\delta$ is a scalar modulo $2$, that is, $\eps=\pm1$ on $I/4I$, and one quotient has three points of order $2$ and the other has none.

\begin{theorem}\label{thm:evencond}
Let $4\mid n$, let $I$ be a lattice with a level $k$, and let $\chi_K(k)=-1$. Then $\SL_2(\eps,I)_k$, that is, $S=S_u+X$ and $T$, is modular data with $p=g_1$ and the following $X$.
\begin{enumerate}
\item If $|Z|=2$, the rank is $\frac n2+5$, and $X=\frac\zeta{\sqrt2}\big(\begin{smallmatrix}1&1\\1&-1\end{smallmatrix}\big)$ in the basis $\frac{c_+-c_-}{\sqrt2}$, $\frac{d_+-d_-}{\sqrt2}$ of $U^\perp$, with $\zeta=\frac p{\sqrt2}(\theta_c-\theta_d)$ for the twists of $c_\pm$, $d_\pm$. If $I=\Z[\eps]$, $p=\Jac nk\frac{1+i^k}{\sqrt2}$ and $\zeta=\Jac nk\,\e(kn/16)$.
\item If $|Z|=4$, the rank is $\frac n4+6$, and $X=pT$ on $U^\perp$, which has dimension $3$.
\end{enumerate}
\end{theorem}

\begin{proof}
The level is aligned by Theorem~\ref{thm:levelk}, so $p=g_1=-g_s$. By Theorem~\ref{thm:decouple} the relations hold if $(XT)^3=pX^2$ and $X^2$ is $\pm1$ on each contrast. The twist $\theta$ at a point of order $2$ satisfies $\theta^4=1$, and the Gauss phase of a group of odd order $m$ has the square $\chi_{-4}(m)=(-1)^{(m-1)/2}$.

(1) One quotient has the order $2m$ with $m$ odd, and there $\theta=\pm i$ and $p^2=\chi_{-4}(m)\,\theta$. The other has the order $2m+2$ if $m=\frac n4$, and $2m-2$ if $m=\frac n4+1$, and there $\theta=1$ if $8$ divides this order, and $\theta=-1$ if not. In both cases $p^2=\theta_d/\theta_c=\pm i$, so $(XT)^3=pX^2$ and $X^2=\zeta^2=\theta_c^2=\pm1$.

(2) Let $\overline T$ be the quotient with three points of order $2$, and $e$ its sign. The other quotient has the order $|\overline T|+e$, so $p^2=\chi_{-4}(|\overline T|+e)=e$. On $U^\perp$, $T^4=1$, so $(XT)^3=p^3T^2=pX^2$, and $X^2=eT^2$ is $\pm1$ on each contrast.

For the metric groups $\overline T_1$ and $\overline T_s$ these are the matrices of Grossman and Izumi \cite[Def.~4.1]{GI} in case (1), and \cite[Def.~6.1]{GI} for $e=1$ and \cite[Def.~7.1]{GI} for $e=-1$ in case (2). The fusion coefficients are non-negative integers by \cite[Thm.~4.4, 6.4, 7.4]{GI}.
\end{proof}

The splitting of labels in two also happens for $\SL_2(\F_q)$ with odd $q$, an instance of the disconnected-centralizer phenomenon \cite{Bonnafe,LusztigDisc}. At $n=4$ one gets $\mathrm{PSU}(3)_5$ for $k\equiv3$ and its complex conjugate for $k\equiv5\pmod8$. At $n=8$ one gets $(G_2)_4$ for $k\equiv7$ and $(F_4)_3$ for $k\equiv13$, and their complex conjugates for $k\equiv17$ and $k\equiv11\pmod{24}$. With $|Z|=4$ one gets $\mathrm{SU}(3)_9/\Z_3$ or its conjugate at $n=12$ over $\Z[\sqrt3]$, and $\mathrm{SU}(5)_5/\Z_5$ at $n=16$ over $\Z[\varphi]$. Here $S$ and $T$ agree with the Kac--Peterson matrices \cite{KacPeterson} after relabeling. With $|Z|=4$ one also gets the modular data of the Drinfeld center of the Asaeda--Haagerup categories, at $n=64$ over $\Z[\frac12(1+\sqrt{17})]$ \cite[\S6]{GI}.

\subsection{\texorpdfstring{$\GL_2$ and $\mathrm U_2$}{GL2 and U2}}\label{sec:GL2}\label{sec:U2}
Let $\Lambda=I^2$, let $W=S_2$ permute the coordinates, and let $F=\eps$. Let $A_2=\ker(\eps^2-1)\subset\T$, a group of order $n(n+4)$ that contains $A_1$ and $A_{(2)}$. There are two tori, the split torus $T_1=A_1\times A_1$, on which $S_2$ acts by the swap, and the Coxeter torus $T_s=A_2$, embedded by $y\mapsto(y,Fy)$, on which the nontrivial element acts by $F$. The deformed center is the diagonal copy of $A_1$, but we do not divide by it and apply Section~\ref{sec:general} with $Z=0$.

\begin{definition}\label{def:GLlabels}
The labels of $\GL_2(\eps,I)$ are
\[
a_g,\ b_g\ (g\in A_1),\qquad c_{x,z}\ (\{x,z\}\subset A_1,\ x\ne z),\qquad d_o\ (o=\{y,Fy\}\subset A_2,\ y\notin A_1),
\]
the analogues of $\chi\circ\det$, $\St\otimes\chi\circ\det$, the principal series and the cuspidal characters of $\GL_2(\F_q)$. The \emph{determinant} of a label is $\det a_g=\det b_g=2g$, $\det c_{x,z}=x+z$ or $\det d_o=y+Fy$, in $A_1$.
\end{definition}

There are $n^2+3n$ labels, for every $n$. The Deligne--Lusztig elements are
\[
R_1(x,z)=\begin{cases}c_{x,z}&x\ne z\\ a_x+b_x&x=z\end{cases},\qquad
R_s(y)=\begin{cases}-d_{\{y,Fy\}}&y\notin A_1\\ a_y-b_y&y\in A_1\end{cases}.
\]

A \emph{$\GL_2$-level} is a nondegenerate $F$-invariant quadratic form $q_2$ on $A_2$. The map $y\mapsto y+Fy$ sends $A_2$ onto $A_1$ with kernel $A_{(2)}=(1-F)A_2$, which is orthogonal to $A_1$. So
\begin{equation}\label{eqS}
\langle y+Fy,h\rangle_1:=\langle y,h\rangle_2\qquad(y\in A_2,\ h\in A_1)
\end{equation}
defines a symmetric nondegenerate bicharacter on $A_1$, and $\langle g,g\rangle_1=q_2(g)$. (If $A_1/2A_1$ is not cyclic, there can be others with this diagonal, which we leave aside.) The form on $T_s$ is $q_2$, and the form on $T_1$ is the hyperbolic form $(x,z)\mapsto\langle x,z\rangle_1$ of the Drinfeld double of $A_1$. They agree at the walls, the points $(x,x)$. So the twists are $q_2(g)$ on $a_g$, $b_g$, $\langle x,z\rangle_1$ on $c_{x,z}$ and $q_2(y)$ on $d_{\{y,Fy\}}$. All labels are uniform, so $S=S_u$, that is,
\[
S\,R_1(x,z)=\frac1n\sum_{x',z'\in A_1}\langle x,z'\rangle_1^{-1}\langle z,x'\rangle_1^{-1}R_1(x',z'),\qquad
S\,R_s(y)=-\frac1{\sqrt{n(n+4)}}\sum_{y'\in A_2}\langle y,y'\rangle_2^{-1}R_s(y').
\]
This is the datum of \cite[Def.~3.1, Thm.~3.6]{GI} for $A_1\times A_1$ with the swap and $A_2$ with $F$.

\begin{theorem}\label{thm:GLmod}
Let $n$ and the lattice $I$ be arbitrary.
\begin{enumerate}
\item At every $\GL_2$-level $S$ is symmetric and unitary, and $S^2$ is induced by $x\mapsto-x$. The dimensions are $1,\eps,\eps+1,\eps-1$ on $a_g,b_g,c_{x,z},d_o$.
\item $(ST)^3=pS^2$ holds if and only if the Gauss phase of $q_2$ is $-1$. Then $p=1$ and $c=0$.
\item Let $\omega_I$ be the unimodular alternating form of $I$, and let $k$ be prime to $n(n+4)$. Then $q_2(y)=\e\big(k\,\omega_I(y,\eps y)\big)$ is a $\GL_2$-level with Gauss phase $\chi_K(k)$, aligned if and only if $\chi_K(k)=-1$.
\end{enumerate}
\end{theorem}

\begin{proof}
As $U^\perp=0$ and the hyperbolic form has Gauss phase $1$, (1) and (2) are Theorems~\ref{thm:uniform} and~\ref{thm:decouple} with \eqref{eq:gendim}. For (3) note that $\omega_I(\eps x,y)=\omega_I(x,\eps^{-1}y)$. So $\omega_I(x,\eps x)$ is a multiple of the norm form, hence indefinite, and its bilinear form is $\omega_I(x,(\eps-\eps^{-1})y)$. The discriminant group of this even lattice $I$ is $(\eps-\eps^{-1})^{-1}I/I=A_2$. By Milgram's formula \cite{MilnorHusemoller} the Gauss sum is $\sqrt{n(n+4)}$ for $k=1$, and $\sigma_k$ multiplies it by $\chi_K(k)$.
\end{proof}

\begin{theorem}[Clebsch--Gordan rule for $\GL_2$]\label{thm:CGGL}
Fix a lattice, any $n$ and a $\GL_2$-level. For $g\in A_1$ let $\Omega_g$ be the sum of all labels of determinant $g$ except the $a_h$. Then
\begin{align*}
R_1(x,z)\otimes R_1(x',z')&=R_1(x+x',z+z')+R_1(x+z',z+x')+\Omega_G,\\
R_s(y)\otimes R_s(y')&=R_s(y+y')+R_s(y+Fy')+\Omega_G,\qquad R_1(x,z)\otimes R_s(y)=-\Omega_G,
\end{align*}
where $G$ is the sum of the determinants of the two factors, with $\det(x,z)=x+z$ and $\det y=y+Fy$. The Verlinde coefficients are non-negative integers. So these are modular data at every aligned level.
\end{theorem}

\begin{proof}
We apply Theorem~\ref{thm:uniformCG} with $Z=0$. The walls are the points $(h,h)$, $h\in A_1$, with the labels $a_h$ and $b_h$, and $T_s$ passes there at $h$. All labels are uniform, so $\mathcal K=0$. On both tori $\phi_i^{(h,h)}(\theta)=\langle\det\theta,h\rangle_1^{-1}$, by \eqref{eqS} for $T_s$, and \eqref{eq:gendim} gives $\hat c^{\,(h,h)}_{ijl}=\eps_i\eps_j\eps_l/n$. As $\langle\ ,\ \rangle_1$ is nondegenerate, the sum over $h$ picks out the labels of determinant $G$, and a count of multiplicities gives $\Omega_G$.

The product with $a_g$ is the translation by $g$, and $b_g=R_1(g,g)-a_g$. So the only negative terms in products are $-d$ in $b_g\otimes d_{\{y,Fy\}}=\Omega_G-d_{\{y+g,Fy+g\}}$ and the terms $-d$ and $-b$ in $R_s(y+y')$ and $R_s(y+Fy')$ for $d\otimes d'$. These two terms differ, as $y,y'\notin A_1$, and each label occurs once in $\Omega_G$.
\end{proof}

\subsubsection*{\texorpdfstring{The group $\mathrm U_2$}{The group U2}} For $\mathrm U_2$ one takes $F=-\eps$. This is Ennola duality \cite{Ennola}, $\mathrm U_2(q)=\GL_2(-q)$, and it exchanges $n$ and $-(n+4)$. All of the above holds with $A_1=\ker(F-1)$ of order $n+4$ and $A_{(2)}=\ker(F+1)$ of order $n$, with the signs of the two tori exchanged. There are $(n+3)(n+4)$ labels, $c_{x,z}$ and $d_o$ have the dimensions $\eps-1$ and $\eps+1$, and $p=-1$, so $c=4$. For $\SL_2$ there is no such dual: $-1$ lies in $W$, so $\SU_2(\eps,I)$ is the same datum as $\SL_2(\eps,I)$.

\subsubsection*{\texorpdfstring{Odd $n$}{Odd n}} If $n$ is odd, every label is uniquely a translate by some $g\in A_1$ of one of determinant $0$. With $c_x=c_{x,-x}$ and $d_y=d_{\{y,-y\}}$ these are the labels of Section~\ref{sec:SL2odd}, and the determinant splits off:
\begin{equation}\label{eq:GLsplit}
\GL_2(\eps,I)\cong\cC(A_1,q_2)\boxtimes\SL_2(\eps,I)\quad\text{at the $\SL_2$-level }\big(q_2^{-1}|_{A_1},\ q_2|_{A_{(2)}}\big),
\end{equation}
because $c_{x,-x}$ has the twist $\langle x,-x\rangle_1=q_2(x)^{-1}$.

A \emph{near-group category} $G+|G|$ is a fusion category whose simple objects are the elements of a finite abelian group $G$ and one more object $\rho$, with $\rho^2=\sum_{g\in G}g+|G|\,\rho$.

\begin{theorem}\label{thm:EG}
Let $n$ be odd, $I$ any lattice, and $q_2$ an aligned $\GL_2$-level. Then $\GL_2(\eps,I)$ is the datum $\mathcal{MD}_{G,G'}(Q,Q')$ of Evans and Gannon \cite[\S4.4]{EG} with $G=A_1$, $G'=A_{(2)}$, $\e(Q)=q_2|_{A_1}$ and $\e(Q')=q_2|_{A_{(2)}}$. So it is the modular data of the Drinfeld center of a near-group category $G+|G|$ whenever their Conjecture~2 holds for that category with these $G'$ and $Q'$.
\end{theorem}

The proof is a comparison of matrices, with $\overline S$ for $S$ and the dictionary of Table~\ref{tab:EGlabels}. For the near-group categories of \cite{RW} attached to $\gamma$ with $\operatorname{tr}\gamma$ odd, i.e.\ $n$ odd, Garoufalidis, Radchenko and Wheeler \cite[Thm.~1.8, 1.9]{GRW} compute the $S$- and $T$-matrices of the center. Up to $\eps\mapsto\eps^{-1}$ and complex conjugation they are those of $\GL_2(\eps,I)$ at an aligned level, if three misprints in \cite[Rem.~4.9]{GRW} are corrected. For the Haagerup--Izumi doubles, Evans \cite{EvansHyp} also obtains the two metric groups from a hyperbolic $\gamma$, as the cokernels of $\gamma\mp1$ with the linking forms of mapping tori.

\subsection{Labels of determinant zero, and \texorpdfstring{$n\equiv2\pmod4$}{n = 2 mod 4}}\label{sec:SL2even}
Let $n$ be even, and let $A_1$ be cyclic with the point $x_0$ of order $2$. For any $\GL_2$-level let $\cC_0$ be the span of the labels of $\GL_2(\eps,I)$ of determinant $0$. Its M\"uger center consists of the labels $\lambda$ in $\cC_0$ with $S_{\lambda\mu}=d_\lambda S_{\one\mu}$ for all $\mu$ in $\cC_0$.

\begin{theorem}\label{thm:evencentre}
Let $n$ be even, let $A_1$ be cyclic, and take any $\GL_2$-level, aligned or not. Then $\cC_0$ is closed under fusion and has $n+4$ labels, and its M\"uger center is $\{\one,J\}$ with $J=a_{x_0}$. The object $J$ is a fermion ($\theta_J=-1$) when $n\equiv2\pmod4$ and a boson ($\theta_J=1$) when $4\mid n$.
\end{theorem}

\begin{proof}
By Theorem~\ref{thm:CGGL}, which holds at every level, fusion is graded by the determinant, so $\cC_0$ is closed under fusion. Its labels are the $a_g$ and $b_g$ with $2g=0$, the $\frac{n-2}2$ labels $c_{x,-x}$ and the $\frac{n+2}2$ labels $d_{\{y,-y\}}$. The monodromy of $a_g$ with $\mu$ is $\langle g,\det\mu\rangle_1$, so the $a_g$ with $2g=0$ centralize $\cC_0$. Conversely, let $\lambda$ centralize $\cC_0$, and put $e=\sum_{g\in A_1}(a_g\otimes\lambda-d_\lambda a_g)$. Then
\[
(Se)_\mu=\big(S_{\lambda\mu}-d_\lambda S_{\one\mu}\big)\sum_{g\in A_1}\langle g,\det\mu\rangle_1^{-1}=0
\]
for every $\mu$, so $e=0$, and $\lambda$ is one of the $a_g$. So the M\"uger center is $\{a_g:2g=0\}=\{\one,J\}$. Finally $\theta_J=\langle x_0,x_0\rangle_1=\e(vn/4)$, where $\langle i\varpi,j\varpi\rangle_1=\e(vij/n)$ for a generator $\varpi$ of $A_1$ and $v$ is odd.
\end{proof}

If $4\mid n$ and $I=\Z[\eps]$, the datum $\SL_2(\eps)_k$ of Theorem~\ref{thm:evencond} is the condensation of the boson $J$ in $\cC_0$, at a $\GL_2$-level that restricts to $q_1^{-1}$ on $A_1$ and to $q_s$ on $A_{(2)}$: fusion with $J$ is translation by $x_0$, and the two labels fixed by $J$ split into $c_\pm$ and $d_\pm$.

Let $n\equiv2\pmod4$. Then no level of $\SL_2$ is aligned: the orders $\frac n2$ and $\frac n2+2$ of $A_1/Z$ and $A_{(2)}/Z$ are odd and different modulo $4$, so one Gauss phase is $\pm1$ and the other $\pm i$. But $\cC_0$ is super-modular, with M\"uger center $\mathrm{sVec}=\{\one,J\}$. We call this \emph{super-modular data}, and modular data that contain it, of twice its global dimension, a \emph{minimal modular extension}. Here $T$ is defined only up to signs on the quotient by $J$, so only $S$ and $T^2$ act, and no alignment is needed. At $n=2$, $\cC_0$ has rank $6$, and it is $\mathrm{PSU}(2)_{10}$ or its complex conjugate, with $\one,J,\St,J\St\mapsto0,10,6,4$ and the two $d$-labels $\mapsto2,8$. At an aligned level let $\mathcal M$ be the set of labels with determinant in $\{0,x_0\}$. As $\frac n2$ is odd, every label is uniquely a translate by some $g\in A_1[n/2]$ of a label in $\mathcal M$. So, as in \eqref{eq:GLsplit}, $\GL_2(\eps,I)\cong\cC(A_1[n/2],q_2)\boxtimes\mathcal M$, and $\mathcal M$ is modular, of rank $2n+6$. By the proof above the centralizer of $\cC_0$ in $\mathcal M$ is $\{\one,J\}$, so $\mathcal M$ is a minimal modular extension of $\cC_0$. For pseudo-unitary super-modular categories such extensions always exist \cite{JohnsonFreydReutter}.

\newpage
\section{\texorpdfstring{$\SU_3$ and its Ennola dual $\SL_3$}{SU3 and its Ennola dual SL3}}\label{sec:SU3}\label{sec:SL3}

This section is about $\SU_3$. Replacing $-\eps$ by $\eps$ turns it into its Ennola dual $\SL_3$, which has relative rank two. The changes for $\SL_3$ are listed at the end.

\subsection{The datum}\label{sec:SU3datum}
Let $I$ be a lattice for $\eps$, $\Lambda=\{t\in I^3:\sum t_i=0\}$, $W=S_3$ and $F=-\eps$, and let $A_1=\ker(F-1)\subset\T$, a group of order $n+4$. As $F^2=-(n+2)F-1$, one has $1+F+F^2=-(n+1)F$. So with $c=(123)$ the tori are
\[
\begin{array}{lll}
T_{\mathrm{id}}=\{t\in A_1^3:\sum t_i=0\} & \text{of order }(n+4)^2 & (\text{class }C_3),\\[1pt]
T_{(12)}=\{(y,Fy,-y-Fy):F^2y=y\} & \text{of order }n(n+4) & (\text{the split class }C_0),\\[1pt]
T_c=\{(y,Fy,F^2y):(n+1)y=0\} & \text{of order }(n+1)^2 & (\text{class }C_1).
\end{array}
\]
The signs are $\eps_w=-\sgn(w)$, as $F$ maps every chamber to its negative. The deformed center is
\[
Z=\{(z,z,z):z\in A_1,\ 3z=0\}\cong A_1[3].
\]
It is trivial if $n\not\equiv2\pmod3$. Otherwise it has order $3$ or $9$, since $A_1$ is generated by two elements. We also write $z$ for $(z,z,z)$.

\subsubsection*{Labels} The labels are listed in Table~\ref{tab:su3}. A point of a torus is a wall if two of its coordinates are equal. So up to $W$ the walls are the points $p_x=(x,x,-2x)$ with $x\in A_1$. Those with $3x=0$ are the points of $Z$, with the labels $\one$, $\Sigma$, $\St$ and the elements $R_C(0)$ of Table~\ref{tab:unip}. The others lie only on $T_{\mathrm{id}}$ and $T_{(12)}$, and each has two labels $v_x^+$, $v_x^-$, with $R_w(p_x)=v_x^++\eps_wv_x^-$. If $Z=0$, then $\eps_wR_w(y)$ is a label at every other point $y$, and all labels are uniform.

\begin{table}[ht]
\centering\small\renewcommand{\arraystretch}{1.2}
\begin{tabular}{llll}
\toprule
label & point & number & dimension\\
\midrule
$\one$, $\Sigma$, $\St$ & the origin & $1$ each & $1$,\ \ $q(q-1)$,\ \ $q^3$\\
$v_x^+$, $v_x^-$ & the walls $p_x=(x,x,-2x)$, $x\in A_1\setminus0$ & $n+3$ each & $q^2-q+1$,\ \ $q(q^2-q+1)$\\
$w_t$ & $\{t_1,t_2,t_3\}\subset A_1$, distinct, with sum $0$ & $\frac16(n+2)(n+3)$ & $(q-1)(q^2-q+1)$\\
$e_y$ & $\{y,Fy\}$ with $F^2y=y\ne Fy$ & $\frac12(n-1)(n+4)$ & $q^3+1$\\
$f_y$ & $\{y,Fy,F^2y\}$ with $(n+1)y=0\ne y$ & $\frac13n(n+2)$ & $(q^2-1)(q+1)$\\
\bottomrule
\end{tabular}
\caption{The labels of $\SU_3(\eps,I)$ for $n\not\equiv2\pmod3$, $q=\eps$.}\label{tab:su3}
\end{table}

\subsubsection*{Special points} Let $Z\neq0$. Then all labels are taken up to translation by $Z$, and some points $x$ that are not walls are fixed modulo $Z$ by a $3$-cycle $w$, that is, $wx=x+z$ with $z\in Z\setminus0$. We call them \emph{special}. Each carries three labels, each with a third of the dimension of $w_t$ or $f_y$. The coordinates of $x$ are $t,t+z,t-z$ in some order, with $3t=0$. So on $\overline T_{\mathrm{id}}$ the special points are $(0,z,-z)$, $z\in Z\setminus0$, where $z$ and $-z$ give the same orbit. On $\overline T_{(12)}$ there are none. On $\overline T_c$ they are the points $(y,Fy,F^2y)$ with $3y=0$ and $Fy\neq y$. If $|Z|=9$, there are none, because $F$ fixes all points of order $3$ of $\T$. If $|Z|=3$, there are two, $x_1$ and $x_{-1}=-x_1$, in different orbits, and we write $x_0$ for the one special orbit on $\overline T_{\mathrm{id}}$.

The space $U^\perp$ consists of the combinations of the three labels at each special point with coefficient sum $0$. So $\dim U^\perp$ is $6$ if $|Z|=3$ and $8$ if $|Z|=9$. As $S_u$ and $T$ do not distinguish the three labels at a special point $x$, we name them $[x,\psi]$, $\psi\in\Z/3$, in any order.

\subsection{The theorem}
The twists at the special points are cube roots of unity. For $|Z|=3$ those at $x_1$ and $x_{-1}$ agree, and we write them as $\e(u/3)$ times the twist at $x_0$, with $u\in\{0,1,-1\}$.

\begin{definition}\label{def:su3X}
Let $X$ be the symmetric matrix that is $0$ outside the special labels, with
\[
X_{[x_i,\psi],[x_j,\phi]}=\tfrac1{\sqrt3}\,\e\big(\tfrac{uij}3\big)\big(\delta_{\psi\phi}-\tfrac13\big)\ (|Z|=3),\qquad
X_{[x,\psi],[x',\phi]}=\delta_{x,x'}\big(\delta_{\psi\phi}-\tfrac13\big)\ (|Z|=9),
\]
where $i,j\in\{0,1,-1\}$, and $x,x'$ run over the special orbits.
\end{definition}

The matrix $(\delta_{\psi\phi}-\frac13)$ is the projection of $\C^3$ onto the vectors with sum $0$. So on $U^\perp$ the block $X$ is the Fourier matrix of $\Z/3$, twice, if $|Z|=3$, and the identity if $|Z|=9$.

\begin{theorem}\label{thm:su3}\label{thm:su3int}\label{thm:sl3int}
Let $n\ge1$, let $I$ be any lattice, and let $\chi_K(k)=-1$. Then $\SU_3(\eps,I)_k$, that is, $S=S_u+X$ and $T$, is modular data. The scalar $p$ is $-\Jac{n+4}3$ if $Z=0$, $ui$ with $u=\pm1$ if $|Z|=3$, and $1$ if $|Z|=9$. The dimensions are the degrees of the finite group \cite{SimpsonFrame} at $q=\eps$, by \eqref{eq:gendim} and Corollary~\ref{cor:rankonedims}. The same holds for $\SL_3(\eps,I)_k$, with $n+4$ replaced by $-n$.
\end{theorem}

For the proof we need the following lemma: the Gauss phases of tori with complex multiplication are fixed by their orders. We use it again in Section~\ref{sec:suzeven} and in Remark~\ref{rem:Xrank2}.

\begin{lemma}\label{lem:eisenstein}
Let $d\in\{3,4\}$, $\zeta=\zeta_d$, and let $M$ be a finite $\Z[\zeta]$-module of order $l^2$, $l>0$ prime to $d$, with a nondegenerate quadratic form $q$ such that $q(\zeta x)=q(x)$. Then $\sum_{x\in M}q(x)=\chi_{-d}(l)\,l$, where $\chi_{-3}(l)=\Jac l3$ and $\chi_{-4}(l)=(-1)^{(l-1)/2}$.
\end{lemma}

\begin{proof}
The Gauss sum is $gl$ with $g^8=1$. As $l$ is prime to $d$, the orbits of $\zeta$ on $M\setminus0$ have $d$ elements, and $q$ is constant on them. So $gl\equiv1$, and hence $g\equiv\chi_{-d}(l)$, modulo $d$ in a ring of cyclotomic integers. This determines $g$, as distinct eighth roots of unity differ by a divisor of $2$.
\end{proof}

\begin{proof}[Proof of the relations in Theorem~\ref{thm:su3}]
The level is aligned, so $p=-g_{\mathrm{id}}=-g_c$, and the Gauss sums of $\overline T_{\mathrm{id}}$ and $\overline T_c$ are $-p(n+4)/\sqrt{|Z|}$ and $-p(n+1)/\sqrt{|Z|}$. The $3$-cycles make both groups modules over $\Z[\zeta_3]$ with invariant forms, and the nonzero points fixed by $\zeta_3$ are the special points. If $Z=0$, the lemma gives $p=-\Jac{n+4}3$. If $|Z|=9$, then $9\mid n+4$, and $\overline T_c$ has the order $l^2$ with $l=\frac13(n+1)\equiv-1\pmod3$, so $p=1$. Let $|Z|=3$, and let $\theta$ be the twist at $x_0$. On each of the two tori $\zeta_3$ fixes $0$ and two special points, and its other orbits have three elements. So, as in the proof of the lemma,
\[
-p\,\tfrac{n+4}{\sqrt3}\equiv1+2\theta,\qquad-p\,\tfrac{n+1}{\sqrt3}\equiv1+2\theta\,\e(u/3),\qquad\text{hence}\qquad\sqrt3\,p\equiv\theta\,\big(1-\e(u/3)\big)\pmod3 .
\]
So $u\neq0$, and $1-\e(u/3)$ is $\sqrt3\,ui$ times a cube root of unity. Cube roots of unity are $1$ modulo $\sqrt3$, so $p\equiv ui$ modulo $\sqrt3$, and $p=ui$, because both are eighth roots of unity.

If $|Z|=9$, then $X=1$ and $T^3=1$ on $U^\perp$, so $(XT)^3=pX^2$. If $|Z|=3$, then on $U^\perp$ the matrices $X$ and $T$ are two copies of the matrices \eqref{eq:pointed} of the form $j\mapsto\e(uj^2/3)$ on $\Z/3$, the second one times $\theta$. The Gauss phase of this form is $ui=p$, so $(XT)^3=pX^2$ by \eqref{eq:scalars}. Moreover $X^2$ agrees on $U^\perp$ with the permutation that exchanges $[x_1,\psi]$ and $[x_{-1},\psi]$. Now apply Theorem~\ref{thm:decouple}.
\end{proof}

For $I=\Z[\eps]$ and $n\equiv2\pmod3$ one finds $u\equiv-k\pmod3$ (and $u\equiv k$ for $\SL_3$ and $3\mid n$). At $n=2$ there are $16$ labels, nine of them at the special points, and $S$ and $T$ are those of $\SU(4)_8/\Z_4$, the condensation of the four simple currents of $\SU(4)_8$, if $k\equiv5\pmod{12}$, and their complex conjugates if $k\equiv7\pmod{12}$. At $n=1$ one gets $\mathrm{PSU}(4)_6$ with its transparent boson condensed.

\subsubsection*{\texorpdfstring{The group $\SL_3$}{The group SL3}} For $\SL_3$ one takes $F=\eps$, so $\eps_w=\sgn(w)$, and $A_1=\ker(F-1)$ has the order $n$. The labels, the block $X$ and the proof are as before, with $-n$ for $n+4$ in the formulas: the tori have the orders $n^2$, $n(n+4)$ and $(n+3)^2$, the center $Z$ is trivial if $3\nmid n$, and the dimensions are those of Table~\ref{tab:su3} at $-q$, up to sign. Only the numbers of labels are different; the rank is $4/|Z|$ less than in Table~\ref{tab:blocks} for $\SU_3$ with the same $|Z|$. Ennola duality also holds for the products: the constants $\hat c$ in Theorem~\ref{thm:uniformCG} for $\SL_3$ are those for $\SU_3$ with $-n$ for $n+4$. The integrality is discussed at the end of Section~\ref{sec:rankone}.

\newpage
\section{The Suzuki and Ree groups}\label{sec:suz}\label{sec:ree}

The parameter $q$ of a Suzuki or Ree group is an odd power of $\ell=2$, respectively $\ell=3$, so $r=\sqrt{\ell q}$ is an integer. Here $q=\eps$ is a unit of $K$, and we require that $r=\sqrt{\ell q}$ lies in $\cO_K$ and has the norm $\ell$. Then $\ell$ divides $\Tr r$, because $(\Tr r)^2=\ell(\Tr q+2)$, and with $t=\frac1\ell\Tr r=(q+1)/r$, $r$ is the larger root of
\[
r^2-\ell t\,r+\ell=0 .
\]
Conversely every integer $t\ge2$ gives such a unit, $q=r^2/\ell=tr-1$. We write $t=N$ for ${}^2B_2$ and $t=m$ for ${}^2G_2$, and collect the parameters in Table~\ref{tab:twisted}. The units of the Suzuki family were suggested by H.~Yadav in a private communication \cite{Yadav}.

\begin{table}[ht]
\centering\small
\begin{tabular}{lcccccl}
\toprule
 & $e$ & $\zeta$ & $\ell=|1+\zeta|^2$ & $t$ & $q+q^{-1}$ & Coxeter classes $C_j$, and $m_j$\\
\midrule
${}^2B_2$ & $4$ & $i$ & $2$ & $N$ & $2N^2-2$ & $m_1=N-1$, $m_3=N+1$\\
${}^2G_2$ & $6$ & $\zeta_6$ & $3$ & $m$ & $3m^2-2$ & $m_1=m-1$, $m_3=m$, $m_5=m+1$\\
\bottomrule
\end{tabular}
\caption{The twisted groups. In both cases $K=\Q(\eps)=\Q\big(\sqrt{\ell(\ell t^2-4)}\big)$.}\label{tab:twisted}
\end{table}

\subsection{Lattice, tori and levels}\label{sec:twistedlattice}
Let $L=K(\zeta)$ and $a=\frac r\ell(1+\zeta)\in L$. As $(1+\zeta)^2=\ell\zeta$, one has $a^2=\zeta q$, $\bar a=\zeta^{-1}a$ and
\begin{equation}\label{eq:quadratic}
a^2-t(1+\zeta)a+\zeta=0 .
\end{equation}
So $\Lambda=\Z[\zeta]\oplus\Z[\zeta]a$ is a ring. It is stable under complex conjugation and contains $\eps=a\bar a$. Let $V=L$, let $W$ be the group of the $2e$ maps $z\mapsto\zeta^jz$ and $z\mapsto\zeta^j\bar z$, the Weyl group of type $B_2$, respectively $G_2$, and let $F(z)=a\bar z$. The coset $WF$ consists of the maps
\[
z\mapsto\zeta^ja\bar z\ \ (\text{the class }C_0)\qquad\text{and}\qquad z\mapsto\zeta^jaz\ \ (\text{the Coxeter class }C_{2j+1}),
\]
where the index of $C_{2j+1}$ counts only up to sign and modulo $2e$. As $a=\sqrt q\,\zeta_{2e}$, these are, up to the factor $\sqrt q$, the reflections and rotations that exchange the two classes of reflections in $W$. We write $T_j$ for the torus of $C_j$, and ${}^2B_2(\eps)_k$, ${}^2G_2(\eps)_k$ for the data on $\Lambda$ at the level $k$ of the next proposition.

\begin{proposition}\label{prop:twisted}
Let $t\ge2$, and write $\mathrm{tr}$ for the trace of $\Q(\zeta)/\Q$.
\begin{enumerate}
\item For $j\ne0$, $T_j\cong\Z[\zeta]/(1+\zeta)m_j$ with $W_{C_j}=\langle\zeta\rangle$ acting by multiplication. The split torus is
\[
T_0\cong\big\{y\in\C/\Z[\zeta]:2y=t(1+\bar\zeta)\,\bar y\big\},\qquad|T_0|=\ell t^2-4,
\]
where $y$ stands for the point $-\bar y+ya$. The deformed center is $Z=0$ for $e=6$. For $e=4$ it has order $2$ and is generated by $z_0=\frac12(1+i)(1+a)$, which is $m_j$ in $T_j$.
\item The formulas
\[
q_j(x)=\e\Big({-}\frac{|x|^2}{\ell m_j}\Big)\ \ (j\ne0),\qquad q_0(y)=\e\Big(\mathrm{tr}\frac{\bar y^2}{1+\zeta}-t|y|^2\Big)
\]
define quadratic forms on the tori. For $e=4$ and even $N$ they are $-1$ at $z_0$. In all other cases they are $1$ on $Z$, and for $k$ prime to the orders of the tori their $k$-th powers are a level, the \emph{level $k$}.
\item The level $k$ is aligned if and only if $\chi_K(k)=-1$. Then $p=\chi_{-4}(k)\,i$ for $e=4$ and $p=\chi_{-3}(k)\,i$ for $e=6$.
\end{enumerate}
\end{proposition}

\begin{proof}[Sketch of proof]
(1) As $\Lambda=\Z[\zeta][a]$, the torus of $z\mapsto\zeta^jaz$ is $\Lambda/(\zeta^ja-1)\Lambda\cong\Z[\zeta]/(P)$, where $P$ is the value of the left side of \eqref{eq:quadratic} at $a=\zeta^{-j}$, and $P$ is a unit times $(1+\zeta)m_{2j+1}$. For $C_0$, \eqref{eq:quadratic} gives $a\,\overline{(x+ya)}=-\bar y+\big(\bar x+t(1+\bar\zeta)\bar y\big)a$, which gives the description of $T_0$, and $|T_0|=|\Nm(q-1)|=q+q^{-1}-2=\ell t^2-4$. A point of $Z$ is killed by $1-\zeta$, which is a unit for $e=6$; for $e=4$ one checks that $z_0$ is fixed by $W$ and $F$.

(2), (3) The form and the function
\[
\omega(x+ya,x'+y'a)=\mathrm{tr}\,\frac{x\bar y'-x'\bar y}{1+\zeta},\qquad Q_0(x+ya)=\mathrm{tr}\,\frac{x\bar y}{1+\zeta}\bmod2
\]
satisfy the hypotheses of Proposition~\ref{prop:linking}, and $T_f\cap\Lambda^\sharp/\Lambda=Z$ for all $f$. A direct computation shows that \eqref{eq:canonical} gives the forms $q_j$, with the value $\e(-m_1/2)$ at $z_0$. For $j\ne0$, $q_j$ is the discriminant form of the negative definite even lattice $\Z[\zeta]$ with $(x,x)=-2m_j|x|^2$ for $e=6$, and with $(x,x)=-m_j|x|^2$ for $e=4$ and odd $N$, where it is a form on $\overline T_j$. By Milgram's formula \cite{MilnorHusemoller} its Gauss phase is $-i$. So is that of $q_0$: the lattice $\Z[\zeta]$ with $(y,y)=2\,\mathrm{tr}\frac{\bar y^2}{1+\zeta}-2t|y|^2$ is even, and it is negative definite because $2/|1+\zeta|<t$. Its discriminant group is $T_0$ for $e=6$, and for $e=4$ it contains $T_0$ as $Z^\perp$. So Proposition~\ref{thm:canonical} applies. For $j\ne0$ the Gauss sum of $q_j$ is $-i\sqrt3\,m_j$, respectively $-i\,m_j$, and $\sigma_k$ multiplies it by $\chi_{-3}(k)$, respectively $\chi_{-4}(k)$. This gives $p=-g_{C_j}$.
\end{proof}

The levels $k$ and $-k$ give complex conjugate data. So we describe the block $X$ for $p=-i$; for $p=i$ it is the complex conjugate of the block at the level $-k$. As in Section~\ref{sec:SU3}, a point is \emph{special} if it is not a wall but has a nontrivial stabilizer.

\subsection{Suzuki groups}\label{sec:reelabels}
Let $N\ge3$ be odd. The labels are listed in Table~\ref{tab:suzlabels}. Here $|\overline T_0|=N^2-2$, $\overline T_j=\Z[i]/m_j$ for $j=1,3$, and the only wall is the origin. The special points are the points of order $2$ on $\overline T_1$ and $\overline T_3$: on each of them one point $D$ is fixed by $\Z/4$, and the other two, $E$ and $iE$, are exchanged by $i$ and fixed by $-1$. The other labels have the degrees of the irreducible characters of ${}^2B_2(q)$ \cite{SuzukiGroups}. There is no analogue of $D$ and $E$ there, because $q$ is even, while here $q$ is a unit.

\begin{table}[ht]
\centering\small\renewcommand{\arraystretch}{1.2}
\begin{tabular}{llll}
\toprule
label & point & number & dimension\\
\midrule
$\one$, $\St$ & the origin & $1$ each & $1$,\ \ $q^2$\\
$\Sigma_1$, $\Sigma_2$ & the origin & $1$ each & $\frac12r(q-1)$\\
$c_\theta$ & $\pm\theta\in\overline T_0\setminus0$ & $\frac12(N^2-3)$ & $q^2+1$\\
$[j,\theta]$ & a free orbit on $\overline T_j$ & $\frac14(m_j^2-4)$ & $D_j$\\
$[j,E,\pm]$ & the orbit $\{E,iE\}$ on $\overline T_j$ & $2$ & $\frac12D_j$\\
$[j,D,v]$ & the point $D$ on $\overline T_j$, $v\in\F_2^2$ & $4$ & $\frac14D_j$\\
\bottomrule
\end{tabular}
\caption{The $N^2+13$ labels of ${}^2B_2(\eps)$, $N$ odd. Here $j=1,3$, $D_1=(q-1)(q+r+1)$ and $D_3=(q-1)(q-r+1)$.}\label{tab:suzlabels}
\end{table}

The space $U^\perp$ has dimension $9$. It is spanned by $\Sigma_1-\Sigma_2$ and, on each Coxeter torus, by one contrast at $E$ and three at $D$. The points $D$ of the two tori are the same point of $\T_\Lambda/Z$ up to $W$: they lift to points $x$ of order $2$, so $fx=x$ implies $-fx=x$, and $-C_1=C_3$. This is why $X$ couples the labels at $D$ on $\overline T_1$ and $\overline T_3$. As $S_u$ and $T$ do not distinguish the four labels at $D$, we name them $[j,D,v]$, $v\in\F_2^2$, in any order.

The block $X$ consists of $S$-matrices of twisted doubles of $\Z/2$ (Section~\ref{sec:X}). Let $b,d,d'$ be orthonormal eigenvectors of $T$ with the eigenvalues $\tau$, $\tau s$, $-\tau s$, where $\tau^4=1$ and $s^2=\pm1$, and on their span let $X$ be
\begin{equation}\label{eq:suzS}
-\frac{i\tau}2\begin{pmatrix}0&\sqrt2&\sqrt2\\\sqrt2&s^2&-s^2\\\sqrt2&-s^2&s^2\end{pmatrix}.
\end{equation}
This is $-i\tau$ times the $S$-matrix of $D^\eta(\Z/2)$ on $V_2^\eta$, and $T$ is $\tau$ times its $T$-matrix, where $d$, $d'$ are the labels $(1,\chi)$ and $\sqrt2\,b=(0,0)-(0,1)$. The double is untwisted if and only if $s^2=1$. For ${}^2B_2$ let $X$ be the sum of the blocks \eqref{eq:suzS} on the three triples $(a_l;d_{1,l},d_{3,l})$, $l=0,1,3$, with
\[
a_0=\tfrac1{\sqrt2}(\Sigma_1-\Sigma_2),\qquad a_j=\tfrac1{\sqrt2}\big([j,E,+]-[j,E,-]\big)\ \ (j=1,3),\qquad d_{j,l}=\tfrac12\sum_{v\in\F_2^2}\chi_l(v)\,[j,D,v],
\]
where $\chi_0,\chi_1,\chi_3$ are the nontrivial characters of $\F_2^2$. The twist $\tau$ of $a_l$ is $1$, $i^{m_1/2}$, $i^{m_3/2}$, and the twist of $d_{j,l}$ is $i^{m_j}=\pm1$, so $s^2=\tau^2$.

\subsection{Ree groups}\label{sec:reeX}
\begin{figure}[ht]
\centering
\includegraphics[width=\textwidth]{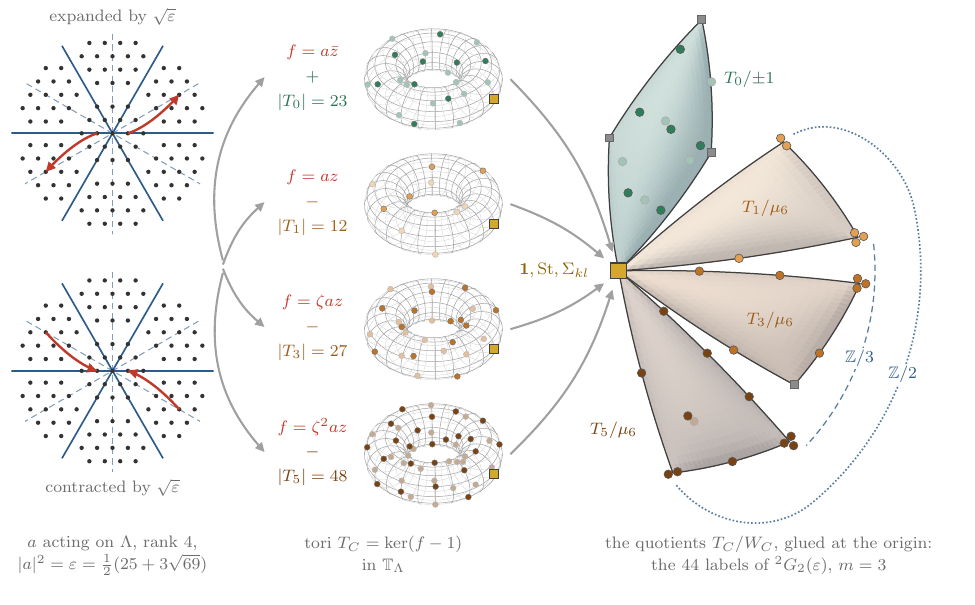}
\caption{The datum ${}^2G_2(\eps)$ for $m=3$. Left: $a$ acting on $\Lambda$, with the mirrors of $W$. Middle: the four tori. Right: their quotients. The dashed and dotted lines join points with stabilizer $\Z/3$ and $\Z/2$ that agree in $\T_\Lambda/W$.}\label{fig:reetori}
\end{figure}

The labels are listed in Table~\ref{tab:reelabels}, and Figure~\ref{fig:reetori} shows them for $m=3$. Here $Z=0$, and the special points have the stabilizers $\Z/2$ and $\Z/3$.

\begin{lemma}\label{lem:reepts}
Let $e=6$, $\zeta_3=\e(1/3)$, and take any level $k$.
\begin{enumerate}
\item Each Coxeter torus has one special orbit with stabilizer $\Z/3$. It consists of two points of order $3$. The twists of the three orbits are $1,\zeta_3,\zeta_3^2$ in some order.
\item There are two special orbits with stabilizer $\Z/2$. They consist of points of order $2$, on $T_1$ and $T_5$ with the twists $\pm1$ for odd $m$, and on $T_0$ with the twists $\pm i$ for even $m$.
\item If $m$ is odd, the origin is the only wall. If $m$ is even, there is one more up to $W$, a point $s_2$ of order $2$ on $T_0$ and $T_3$.
\end{enumerate}
\end{lemma}

\begin{proof}
It is enough to take $k=1$, as $k$ is prime to $6$. (1) As $1-\zeta^2$ is an associate of $1+\zeta$, the points of $\Z[\zeta]/(1+\zeta)m_j$ fixed by $\zeta^2$ are the multiples of $m_j$. The twist of $\pm m_j$ is $\e(-m_j/3)$, and $m_1,m_3,m_5$ are $m-1,m,m+1$. (2), (3) A wall other than the origin is fixed by two orthogonal reflections (see the proof of Lemma~\ref{lem:twocases}). So it has order $2$ and lies on $T_0$ and on a Coxeter torus, and conversely such points are walls. The points of order $2$ on $T_j$, $m_j$ even, form one orbit with the twist $\e(-m_j/4)=(-1)^{m_j/2}$. For odd $m$ they lie on $T_1$ and $T_5$ only, and $m_5=m_1+2$. For even $m$ they lie on $T_3$ and $T_0$ only. On $T_0$ they are the points $y=\frac12x$ with $x=1,\zeta,\zeta^2$, and $q_0(\frac12x)=\e\big(\frac14\mathrm{tr}\frac{\bar x^2}{1+\zeta}-\frac m4\big)$, where the trace is $1,-1,0$. As $a^2\equiv\zeta$ and $\bar x\equiv x^2$ modulo $2$, this is the point $\frac12x(x+a)$ of $\T_\Lambda$, and $\zeta a$ maps it to $\frac12x(\zeta^2+\zeta xa)$. So only the one with $x=\zeta^2$ lies on $T_3$.
\end{proof}

At the wall $s_2$ the centralizer is of the type of $\SL_2$, and there are two labels $\rho_+$, $\rho_-$ with $R_{T_0}(s_2)=\rho_++\rho_-$ and $R_{T_3}(s_2)=\rho_+-\rho_-$. This is the pattern of a finite Ree group at its class of involutions, whose centralizer is $\Z/2\times\mathrm{PSL}_2(q)$ \cite{Ree,Ward}. The labels at the origin, at $s_2$ and at the free orbits have the degrees of the irreducible characters of ${}^2G_2(q)$ \cite{Ward}, and the special points have no counterpart there.

\begin{table}[ht]
\centering\small\renewcommand{\arraystretch}{1.2}
\begin{tabular}{lllll}
\toprule
label & point & $m$ odd & $m$ even & dimension\\
\midrule
$\one$, $\St$ & the origin & $1$ each & $1$ each & $1$,\ \ $q^3$\\
$\Sigma_{13},\Sigma_{19}$ & the origin & $1$ each & $1$ each & $\frac16r(q-1)(q+r+1)$\\
$\Sigma_{15},\Sigma_{17}$ & the origin & $1$ each & $1$ each & $\frac13r(q-1)(q+1)$\\
$\Sigma_{35},\Sigma_{37}$ & the origin & $1$ each & $1$ each & $\frac16r(q-1)(q-r+1)$\\
$\rho_+$, $\rho_-$ & the wall $s_2$ & --- & $1$ each & $q^2-q+1$,\ \ $q(q^2-q+1)$\\
$c_\theta$ & $\pm\theta\in T_0$, $2\theta\ne0$ & $\frac12(3m^2-5)$ & $\frac12(3m^2-8)$ & $q^3+1$\\
$[0,\theta,\pm]$ & $\theta\neq s_2$ of order $2$ on $T_0$ & --- & $2+2$ & $\frac12(q^3+1)$\\
$[j,\theta]$ & a free orbit on $T_j$ & \multicolumn{2}{c}{$\lfloor\frac12(m_j^2-1)\rfloor$} & $D_j$\\
$[j,\theta,\pm]$ & $\theta$ of order $2$ on $T_1$, $T_5$ & $2+2$ & --- & $\frac12D_j$\\
$[j,\theta,\psi]$ & $\theta$ of order $3$ fixed by $\Z/3$ & $3+3+3$ & $3+3+3$ & $\frac13D_j$\\
\bottomrule
\end{tabular}
\caption{The $3m^2+17$ or $3m^2+18$ labels of ${}^2G_2(\eps)$, and their numbers for odd and even $m$. Here $j=1,3,5$, $D_1=(q^2-1)(q+r+1)$, $D_3=(q-1)(q^2-q+1)$ and $D_5=(q^2-1)(q-r+1)$.}\label{tab:reelabels}
\end{table}

The space $U^\perp$ has dimension $12$. It is spanned by four combinations of the $\Sigma_{kl}$, two contrasts at the special points with stabilizer $\Z/2$ and six at those with stabilizer $\Z/3$. Again $X$ couples the contrasts at points that agree in $\T_\Lambda/W$. If $f\in C_1$ and $\zeta^2$ fix $x$, then so do $\zeta^2f\in C_5$ and $\zeta^4f\in C_3$, so the special points of order $3$ lie in one $W$-orbit. So do those of order $2$: use $f$ and $-f$ for odd $m$, and the map $x\mapsto\zeta^2\bar x$ for even $m$.

For $j\in\Z/3$ let $[x_j,\psi]$, $\psi\in\Z/3$, be the labels at the special orbit with the twist $\zeta_3^j$, again in any order, and put $v_{j,h}=\frac1{\sqrt3}\sum_\psi\zeta_3^{h\psi}[x_j,\psi]$ for $h=\pm1$. Let $d,d'$ be the normalized differences of the two labels at the special orbits with stabilizer $\Z/2$. The non-uniform almost characters of ${}^2G_2$ \cite{GeckMalleFourier} are, up to signs,
\begin{gather*}
b=\tfrac12(\Sigma_{13}-\Sigma_{19}-\Sigma_{35}+\Sigma_{37}),\qquad c=\tfrac1{\sqrt{12}}(\Sigma_{13}-\Sigma_{19}-2\Sigma_{15}+2\Sigma_{17}+\Sigma_{35}-\Sigma_{37}),\\
a_1=\tfrac1{\sqrt3}(\Sigma_{19}-\Sigma_{15}+\Sigma_{37}),\qquad a_{-1}=\tfrac1{\sqrt3}(\Sigma_{13}-\Sigma_{17}+\Sigma_{35}).
\end{gather*}
For ${}^2G_2$ let $X$ be $-i$ on $c$, the block \eqref{eq:suzS} with $\tau=1$ on $(b;d,d')$, and
\begin{equation}\label{eq:reeX}
Xa_h=\frac1{\sqrt3}\sum_{j\in\Z/3}v_{j,h},\qquad Xv_{j,h}=\frac1{\sqrt3}\,a_{-h}-\frac i3\sum_{l\in\Z/3}\,\sum_{g=\pm1}gh\,\zeta_3^{-gh(j+l)}\,v_{l,g}\qquad(h=\pm1).
\end{equation}
On these last eight vectors $X$ is $-i$ times the $S$-matrix of $D(\Z/3)$ on $V_3$, and $T$ is its $T$-matrix: $i^hv_{j,h}$ is the label $(h,\chi)$ of twist $\chi(h)=\zeta_3^j$, and $h\,a_h$ is $\frac1{\sqrt3}\sum_\chi\chi(h)\,(0,\chi)$.

\pagebreak
\subsection{The theorem}\label{sec:twistedthm}
\begin{theorem}\label{thm:twisted}\label{thm:suz}\label{thm:ree}\label{thm:suzint}\label{thm:reeint}
Let $N\ge3$ be odd, respectively $m\ge2$, and let $\chi_K(k)=-1$. Then ${}^2B_2(\eps)_k$, respectively ${}^2G_2(\eps)_k$, that is, $S=S_u+X$ and $T$, is modular data. The central charge is $6$ if $p=-i$, and $2$ if $p=i$. The dimensions are those in Tables~\ref{tab:suzlabels} and~\ref{tab:reelabels}, and the global dimension is $S_{\one\one}^{-2}$ with
\[
S_{\one\one}^{-1}=\frac{(q-1)(q^2+1)}r\ \ ({}^2B_2),\qquad S_{\one\one}^{-1}=\frac{(q-1)(q^3+1)}{\sqrt q}\ \ ({}^2G_2).
\]
The dimensions and the fusion coefficients do not depend on $k$.
\end{theorem}

\begin{proof}[Proof of the relations]
Let $p=-i$. The matrices $S'$, $T'$ of a twisted double satisfy $(S'T')^3=S'^2$, and $S'^2$ is charge conjugation, which is trivial for $\Z/2$. So on a block \eqref{eq:suzS}, $(XT)^3=-i\tau^4X^2=pX^2$ by \eqref{eq:scalars}, and $X^2=-\tau^2$. For ${}^2B_2$ this shows that $S^2$ exchanges $\Sigma_1$ and $\Sigma_2$, exchanges $[j,E,+]$ and $[j,E,-]$ if $i^{m_j}=1$, and translates the labels at $D$ by the $v_0\in\F_2^2$ with $\chi_l(v_0)=-\tau^2$, $\tau$ the twist of $a_l$. For ${}^2G_2$ the relation also holds on $c$, and on the block \eqref{eq:reeX}, where $X^2$ exchanges $a_1$ and $a_{-1}$, and $v_{j,1}$ and $v_{j,-1}$. So $S^2$ exchanges $\Sigma_{13}$ and $\Sigma_{19}$, $\Sigma_{15}$ and $\Sigma_{17}$, $\Sigma_{35}$ and $\Sigma_{37}$, the two labels at each special orbit with stabilizer $\Z/2$, and $[x_j,\psi]$ and $[x_j,-\psi]$. Now apply Theorem~\ref{thm:decouple}. The dimensions are Corollary~\ref{cor:rankonedims} and, at the wall, \eqref{eq:gendim}.
\end{proof}

It is enough to prove the integrality at one level (see the end of Section~\ref{sec:rankone}). Indeed, in the basis of the labels $X$ is the same matrix at all levels with $p=-i$, and its entries lie in $\Q(i)$, respectively in $\sqrt3\,\Q(\sqrt{-3})$. So if $\chi_K(l)=1$, $\sigma_l$ maps it to the block at the level $kl$, with the same sign as $S_u$ in Section~\ref{sec:galois}.

The products of the Deligne--Lusztig elements are given by Theorem~\ref{thm:uniformCG}. For ${}^2B_2$ the only wall is the origin, and $\mathcal K=0$. For ${}^2G_2$ there is one more wall if $m$ is even, and products of two Coxeter elements leave the uniform space, which does not happen in the other families.

\subsection{Other levels and other lattices}\label{sec:reelevels}
Theorem~\ref{thm:twisted} is about the aligned levels $k$ on $\Lambda$. There are others on $\Lambda$, for ${}^2B_2$ with every odd $N$ and for ${}^2G_2$ with $4\mid m$, and there are larger lattices. For ${}^2B_2$ with odd $N$ the lattice $\Lambda+\Z z_0$ gives the same quotients of the tori by the deformed center, with the same action, so the same data. Others give new data. If $N^2-2$, respectively $3m^2-4$, is divisible by the square of an odd prime $\ell'$, there is a ring that contains $\Lambda$ with index $\ell'^2$ and is stable under $W$ and $F$, and the rank is the same as on $\Lambda$. The first cases are $N=39$ with $\ell'=7$, for odd $N$, and $m=18$ with $\ell'=11$. If $4\mid m$, there is also a ring that contains $\Lambda$ with index $4$, where all three points of order $2$ of $T_0$ are walls, the special orbits with stabilizer $\Z/2$ lie on $T_3$, and the rank is $3m^2+20$.

\begin{conjecture}[Ree data on other lattices]\label{conj:reelattice}
Let $\Lambda'\subset L$ be a lattice that is stable under $W$ and $F$. At every aligned level for ${}^2G_2$ on $\Lambda'$ with $p=-i$, $S=S_u+X$ and $T$ are modular data, where $X$ is given as in Section~\ref{sec:reeX}.
\end{conjecture}

Theorem~\ref{thm:twisted} is the case of the levels $k$ on $\Lambda$. The levels with $p=i$ give the conjugate data.

\subsection{\texorpdfstring{Suzuki groups with even $N$: a fermion}{Suzuki groups with even N: a fermion}}\label{sec:suzeven}
Let $N\ge2$ be even. Then there is no aligned level, neither on $\Lambda$ nor on any other lattice in $L$ that is stable under $W$ and $F$. For such a lattice $\ker(a-1)$ has the order $2(N-1)^2$, so it contains exactly one point $z$ of order $2$. It is fixed by $i$ and by $a$, so it also lies in $\ker(\bar a-1)$, $\bar a=-ia$, whose only point of order $2$ is $\bar z$. Hence $\bar z=z$ and $Z=\{0,z\}$, and $\overline T_1$ and $\overline T_3$ are $\Z[i]$-modules of the odd orders $(N-1)^2$ and $(N+1)^2$. By Lemma~\ref{lem:eisenstein} their Gauss phases are $\chi_{-4}(N-1)$ and $\chi_{-4}(N+1)$ at every level. These are opposite, while both tori have the sign $-1$.

The way out is the one of Section~\ref{sec:SL2even} for $n\equiv2\pmod4$. By Proposition~\ref{prop:twisted}(2) the generator $z_0$ of $Z$ has the twist $-1$. So we do not divide by $Z$ but let $z_0$ be a transparent fermion $J$.

\begin{theorem}\label{thm:suzeven}
For every even $N\ge2$ there are super-modular data of rank $2(N^2+4)$ whose labels are $\lambda$ and $J\lambda$, where $\lambda$ runs over the $N^2+4$ labels of ${}^2B_2$ on the quotient by $Z$. For every $c\in\Z/8$ they have a minimal modular extension of rank $4N^2+10$ with central charge $c$, and it is modular data. Its global dimension is $2(q-1)^2(q^2+1)^2/q$.
\end{theorem}

The super-modular data are explicit. Take the $k$-th powers of the forms $q_j$ of Proposition~\ref{prop:twisted}(2), with $k$ prime to the orders of the tori. The twists of $\lambda$ and $J\lambda$ are the values of the form at the two points of $T_j$ above the point of $\lambda$. The bilinear forms are nondegenerate on the groups $\overline T_j$, so $S_u$ is defined by \eqref{eq:Su}. The only special point is the point of order $2$ of $\overline T_0$, with two labels $c_+$ and $c_-$. So $U^\perp$ is spanned by $A=\Sigma_1-\Sigma_2$ and $B=c_+-c_-$, and we put
\[
\hat S=S_u+\tfrac i2\big(AB^{\mathsf T}+BA^{\mathsf T}\big).
\]
The entry of $S$ is $\frac12\hat S_{\lambda\mu}$ at each of the four pairs formed by $\lambda$ or $J\lambda$ and $\mu$ or $J\mu$. The minimal modular extension has in addition two labels $\rho$, $J\rho$ for each of the $N^2-2$ free orbits on the tori $\overline T_j$, and six labels fixed by $J$. We omit its matrices and the proof (see the end of Section~\ref{sec:rankone}).

\section{Conjectures and future directions}\label{sec:future}

\subsection{Higher rank}\label{sec:higher}
The construction makes sense for $\GL_r$ and $\mathrm U_r$ with every $r$. Here $\Lambda=I^r$, $F=\pm\eps$ acts diagonally, $W=S_r$ permutes the coordinates, and we take $Z=0$. For $\GL_r$ the labels are the functions $o\mapsto\lambda_o$ from $F$-orbits on $\T$ to partitions with $\sum_o|o||\lambda_o|=r$, as in Green's parametrization of the characters of $\GL_r(\F_q)$ \cite{Green}, and for $\mathrm U_r$ one takes the orbits of $-\eps$.

\begin{theorem}\label{thm:GLk}
Let $r\ge2$, let $I$ be any lattice and $n\ge1$, and let $k$ be prime to $\prod_f|T_f|$.
\begin{enumerate}
\item Take $Y=\Z^r$ with its standard form, and add $\frac12\big((\lambda_1,\lambda_1)+(\lambda_2,\lambda_2)\big)$ to the exponent in \eqref{eq:levelk}. The $k$-th powers of these forms are a level for $F=\pm\eps$, the level $k$ of $\GL_r$ and $\mathrm U_r$.
\item Every label of $\GL_r(\eps,I)_k$ and $\mathrm U_r(\eps,I)_k$ is uniform, and so is every label of $\SL_r(\eps,I)_k$ if $r$ is prime to $n$, and of $\SU_r(\eps,I)_k$ if $r$ is prime to $n+4$. So $S=S_u$, there is no block $X$, and these data satisfy the $\SL_2(\Z)$ relations if and only if the level $k$ is aligned.
\end{enumerate}
\end{theorem}

\begin{proof}
For (1) let $\omega=\bigoplus_i\omega_I$ and $Q_0(t)=\sum_i\rho(t_i)$ for $t\in I^r$, where $\rho(ae_1+be_2)=a^2+ab+b^2\bmod2$. The form $\omega$ is unimodular. As $\rho$ is $1$ on the nonzero elements of $I/2I$, it is a quadratic refinement of $\omega_I$ that is invariant under $\SL_2(\Z)$. So $Q_0$ is a theta characteristic, and it vanishes on $\Lambda_s=\{a(e_i-e_j)\}$ for the transposition $s=(ij)$. As $\Lambda^\sharp=\Lambda$, Proposition~\ref{prop:linking} gives a level with $Z=0$, and the forms \eqref{eq:canonical} are those of (1). For $\SL_r$ and $\SU_r$ in (2) the deformed center is the $r$-torsion of $\ker(\eps-1)$ or $\ker(\eps+1)$, which have the orders $n$ and $n+4$. So $Z=0$ here too.

By Theorem~\ref{thm:decouple} it remains to show that $U^\perp=0$. As $Z=0$, $W_x$ consists of the permutations that preserve the coordinates of $x$, a product of symmetric groups, and $\Phi(x)$ is empty or one coset $W_xf$. This coset has as many unipotent characters as $W_x$-classes: if $f$ permutes $d$ factors $S_l$ cyclically, both numbers are the number of classes of $S_l$. By Section~\ref{sec:uniformCG} these classes correspond to the orbits of the groups $W_i$ on the tori $\overline T_i$. So there are as many labels as orbits, and the elements $R_i(y)$, one for each orbit, are linearly independent by Theorem~\ref{thm:orth}.
\end{proof}

\begin{conjecture}\label{conj:aligned}
For every simply laced $Y$ the level $k$ of Theorem~\ref{thm:levelk} is aligned if and only if $\chi_K(k)=-1$. The same holds for the level $k$ of $\GL_r$ and $\mathrm U_r$ for every $r$.
\end{conjecture}

By Proposition~\ref{thm:canonical} it is enough that at $k=1$ the Gauss phase is the same on all tori. For $Y=A_1$ and $Y=A_2$ this is shown in the proof of Theorem~\ref{thm:levelk}. A natural approach is the action of $W$ and $F$ on theta functions through the Schr\"odinger representation \cite{LionVergne,Mumford}.

\pagebreak[3]
\begin{remark}\label{rem:Xrank2}
Numerically, there are blocks $X$ that give modular data for the split group $G_2$ on a lattice strictly between $I\otimes Y$ and $I\otimes Y^*$, $Y=A_2$, with $n\not\equiv1\pmod3$ and $2\le n\le15$ (on $I\otimes Y$ itself there is no level), and for ${}^2F_4$ on $D_4\oplus rD_4^*$ with $r=N+\sqrt{N^2-2}$ and $N=2,3,4$, where $p=-1$.

Not every coset has an aligned level. For $\mathrm{Sp}_4$ with odd $n$ the tori of $f=F$ and $f=cF$, $c$ a Coxeter element, are $\Z[i]$-modules of orders $n^2$ and $(n+2)^2$ with $\eps_f=1$. By Lemma~\ref{lem:eisenstein} their Gauss phases are $\chi_{-4}(n)=-\chi_{-4}(n+2)$ at every level. The same argument, with $\chi_{-3}$ and the orders $n^2$ and $(n+1)^2$, applies to $G_2$ if $n\equiv1\pmod3$.
\end{remark}

\begin{conjecture}\label{conj:KP}
If $\chi_K(k)=-1$, the fusion coefficients in Theorem~\ref{thm:GLk} are non-negative integers.
\end{conjecture}

For $r=2$ this holds by Theorem~\ref{thm:CG} and the proof of Theorem~\ref{thm:CGGL}, which applies to the level $k$ as well. For $r=3$ it holds by Theorem~\ref{thm:su3}, except possibly for $\GL_3$ with $3\mid n$ and for $\mathrm U_3$ with $3\mid n+4$: in the other cases the determinant splits off as in \eqref{eq:GLsplit}. Numerically, it holds in small cases with $r\le5$, for instance for $\GL_4$ and $\GL_5$ at $n=1$.

\subsubsection*{Hecke categories} He and Liu \cite{HeLiu} construct a category $\mathcal C_0(S_r)$ that is generated by $r-1$ marked copies of the Fibonacci category. Its simple objects $X_w$, $w\in S_r$, multiply like the basis $q^{-\ell(w)/2}T_w$ of the Iwahori--Hecke algebra of $S_r$ at $q=\varphi^2$, the unit $\eps$ with $n=1$.

\begin{conjecture}[Hecke categories]\label{conj:hecke}
For every $r\ge2$ the Drinfeld center of $\mathcal C_0(S_r)$ has the modular data $\SL_r(\varphi^2)_k$ for some $k$ with $\chi_K(k)=-1$.
\end{conjecture}

For $r=2$ this is Example~\ref{ex:n3}. The global dimensions agree, and the simple summands of the induction of $\one$ to the center have the dimensions of the unipotent labels of $\SL_r(\varphi^2)$, by \eqref{eq:gendim} and \cite{GeckPfeiffer,OstrikRank3}. The Fibonacci category is the Haagerup--Izumi category $\mathcal H_m^\omega$ with $m=1$, and for $r$ prime to $m$ one expects analogous categories over $\mathcal H_m^\omega$ with the data $\SL_r(\eta^2,I)_k$ (Example~\ref{ex:HI}).

\subsection{Near-group categories}\label{sec:SY}
The near-group categories $A_1+|A_1|$ exist for every $n$ and every lattice \cite{RW}, because $A_1$ is generated by two elements. For odd $n$ their centers have, up to Galois conjugation, the modular data $\GL_2(\eps,I)$ at an aligned level (Section~\ref{sec:GL2}). The first conjecture makes \cite[Conj.~3.7]{GI} precise for even $n$.

\begin{conjecture}\label{conj:NG}
For every even $n$ and every $I$ there is an aligned $\GL_2$-level at which $\GL_2(\eps,I)$ is the modular data of the Drinfeld center of a near-group category $A_1+|A_1|$.
\end{conjecture}

A \emph{stretched near-group} $G+l|G|$ is defined like a near-group category, but with $\rho^2=\sum_{g\in G}g+l|G|\,\rho$; for its double see \cite{SWY}. In the following conjectures $k$ is any number with $\chi_K(k)=-1$, $\overline T_0$ is the split torus, that is, $\overline T_{(12)}$ for $\SU_3$, and $q_0$ is the form of the level $k$ on it.

\begin{conjecture}\label{conj:Z540}
There is a stretched near-group category of type $\Z/5+40$ whose Drinfeld center has the modular data $\SU_3(\varphi^4,\Z[\varphi])_k\boxtimes\cC(\overline T_0,q_0^{-1})$, where $\varphi=\frac12(1+\sqrt5)$.
\end{conjecture}

The fusion rules in the next conjecture were suggested by H.~Yadav \cite{Yadav}.

\begin{conjecture}[The Suzuki--Yadav series]\label{conj:SY}
For every odd $N\ge3$ there is a stretched near-group category of type
\[
\Z/(N^2-2)+2N(N^2-2)
\]
whose Drinfeld center has the modular data ${}^2B_2(\eps)_k\boxtimes\cC(\overline T_0,q_0^{-1})$, where $\eps+\eps^{-1}=2N^2-2$.
\end{conjecture}

The Ree data lead to a second family. It was not predicted in the study of stretched near-groups; it is suggested only by the data.

\begin{conjecture}\label{conj:reeNG}
For every odd $m\ge3$ there is a stretched near-group category of type
\[
\Z/(3m^2-4)+(3m^2-1)(3m^2-4)
\]
whose Drinfeld center has the modular data ${}^2G_2(\eps)_k\boxtimes\cC(T_0,q_0^{-1})$, where $\eps+\eps^{-1}=3m^2-2$.
\end{conjecture}

The first members are $\Z/7+42$ and $\Z/23+230$ in the Suzuki--Yadav series, and $\Z/23+598$ and $\Z/71+5254$ in the second family. If these three conjectures hold, the first factors are the modular data of modular fusion categories, the centralizers of $\cC(\overline T_0,q_0^{-1})$ in these centers.

The evidence is the same in the three cases. Let $M=|\overline T_0|$, let $M+lM$ be the type in the conjecture, and let $Q$ be the dimension of $\St$. Then $\sqrt Q-1/\sqrt Q=l\sqrt M$, so $\dim\rho=\sqrt{MQ}$, and the global dimensions agree. The vector
\[
\sum_{\theta\in\overline T_0}R_{\overline T_0}(\theta)\boxtimes\theta
\]
contains the vacuum once, has the dimension $M(1+Q)$ of the category, and is fixed by $S$ and $T$ (Theorem~\ref{thm:uniform}), as the class of the Lagrangian algebra must be. It determines a ring homomorphism from the Verlinde ring of the product to the near-group ring, with $\St\mapsto\one+l\rho$.

For even $m$ the group $T_0$ has three points of order $2$, and at each of them $R_{T_0}(\theta)$ is the sum of two labels. So a category with this Lagrangian algebra has $M+4$ simple objects instead of $M+1$.

\begin{conjecture}\label{conj:reeeven}
For every even $m\ge2$ there is a fusion category whose Drinfeld center has the modular data ${}^2G_2(\eps)_k\boxtimes\cC(T_0,q_0^{-1})$, with $\eps$ as in Conjecture~\ref{conj:reeNG}. Its simple objects are the elements of $T_0$, which are invertible, and four objects of dimension $\frac12\eps(\eps-1)$.
\end{conjecture}

\subsection{Algebras and module categories}\label{sec:algebras}
For a finite group of Lie type $G$ with a Borel subgroup $B$, the functions on $G/B$ are a commutative algebra in the category of representations, and their character is $R_T(1)$ for the split torus $T$. The same algebra should exist here. Let $\overline T_0$ be the split torus, $\overline T_0=A_1^r$ for $\GL_r$, with its group $W_0$, its form $q_0$ and its elements $R_0(\theta)$, whose multiplicities are non-negative. By \eqref{eq:Su}, $S$ and $T$ act on the $R_0(\theta)$ as on the simple objects of $\cC(\overline T_0,q_0)$. This is how a modular category is related to the local modules of a connected \'etale algebra \cite{DMNO} in it.

\begin{conjecture}[Functions on $G/B$]\label{conj:flag}
Let $\mathbf G(\eps,I)_k$ with $\chi_K(k)=-1$ be of relative rank one, or let $\mathbf G=\GL_r$. If some modular fusion category has these modular data, then there is one, $\cC$, in which $R_0(0)$ is a connected \'etale algebra $A$ whose simple local modules are the $R_0(\theta)$, $\theta\in\overline T_0$, and form $\cC(\overline T_0,q_0)$.
\end{conjecture}

The category $\cC_A$ of all $A$-modules is then a fusion category with $\sum_\theta|\mathrm{Stab}_{W_0}(\theta)|$ simple objects and with the Drinfeld center $\cC\boxtimes\cC(\overline T_0,q_0^{-1})$ \cite[Cor.~3.30]{DMNO}. These are the categories in Conjectures~\ref{conj:Z540} to~\ref{conj:reeeven}. For $\SL_2$ with odd $n$ the near-group category $A_1+|A_1|$ of \cite{RW} is such a $\cC_A$, and for $\GL_r$ with $n=1$ there are $r!$ simple objects, as in $\mathcal C_0(S_r)$. For the quantum group categories in Example~\ref{ex:n3} and Sections~\ref{sec:SL2four} and~\ref{sec:SU3}, $A$ comes from a conformal embedding \cite{SchellekensWarner}, for instance $(G_2)_3\subset(E_6)_1$, $(F_4)_3\subset\mathrm{SO}(26)_1$ and $\SU(4)_8\subset\mathrm{SO}(20)_1$.

\subsubsection*{Lagrangian algebras} Let $H\subset\overline T_0$ be a subgroup with $q_0|_H=1$ and $|H|^2=|\overline T_0|$. Then $\sum_{\theta\in H}R_0(\theta)$ is fixed by $S$ and $T$. In the situation of Conjecture~\ref{conj:flag} it is a Lagrangian algebra, so $\cC$ is the Drinfeld center of a fusion category, with $\#\{(w,\theta)\in W_0\times H:w\theta\in H\}$ simple objects. In Example~\ref{ex:HI} with $I=\Z[\eta]$ this number is $2m$, as for $\mathcal H_m^1$. The Lagrangian algebras in $\cC$ correspond to the indecomposable module categories over this fusion category \cite[Prop.~4.8]{DMNO}, and not all of them come from a subgroup. For $m=3$ there are two such $H$. Besides the two sums only their mean is fixed by $S$ and $T$, contains $\one$ once and has non-negative integral multiplicities. The numbers of simple objects are $6$, $6$ and $4$, as for the three fusion categories in the Morita class of $\mathcal H_3^1$ \cite{GrossmanSnyder}.

\subsubsection*{Other Levi subgroups and other tori} For $\GL_r$ one can replace the split torus by a Levi subgroup $\mathbf L=\prod\GL_{r_i}$. The Harish-Chandra induction $R_i^{\mathbf L}(y)\mapsto R_i(y)$ commutes with $S$ and $T$, and the image of $\one$, which stands for the functions on $G/P$, should be an algebra whose local modules have the data of $\mathbf L$. For the other tori $R_i(0)$ is only virtual, like the cohomology of a Deligne--Lusztig variety. If $\eps_i=-1$, no \'etale algebra in $\cC$ can have the local modules $\cC(\overline T_i,q_i)$, because the central charges differ by $4$.

\appendix
\newpage
\section{Notation}\label{app:notation}
Table~\ref{tab:notation} collects the notation that is used throughout the paper.

{\small\setlength{\LTcapwidth}{.86\textwidth}
\begin{longtable}{@{}lll@{}}
\toprule
Symbol & Meaning & Section\\
\midrule
\endfirsthead
\toprule
Symbol & Meaning & Section\\
\midrule
\endhead
\bottomrule
\endfoot
\endlastfoot
\multicolumn{3}{@{}l}{\emph{The unit and the lattice}}\\*
$\eps$ & a unit $\eps>1$ of norm one, in place of the prime power $q$ & \ref{sec:SL2odd}\\
$K$, $\sigma$, $\chi_K$ & the real quadratic field $\Q(\eps)$, its conjugation and its quadratic character & \ref{sec:SL2odd}, \ref{sec:input}\\
$n$ & $\eps+\eps^{-1}-2$ & \ref{sec:SL2odd}\\
$I$ & a lattice of rank two in $K$ with $\eps I=I$, for instance $\Z[\eps]$ & \ref{sec:SL2odd}\\
$\T$, $A_1$, $A_{(2)}$ & $(I\otimes\R)/I$ and its subgroups $\ker(F-1)$, $\ker(F+1)$, of orders $n$, $n+4$ if $F=\eps$ & \ref{sec:SL2odd}\\
$N$, $m$ & parameters of ${}^2B_2$ and ${}^2G_2$: $\eps+\eps^{-1}=2N^2-2$ and $3m^2-2$ & \ref{sec:rankone}\\
\midrule
\multicolumn{3}{@{}l}{\emph{The reflection coset and its tori}}\\*
$\Lambda$, $\T_\Lambda$ & the lattice and its real torus $(\Lambda\otimes\R)/\Lambda$ & \ref{sec:input}\\
$W$, $F$, $f$ & the reflection group, the Frobenius map, and an element of the coset $WF$ & \ref{sec:input}\\
$T_f$, $W_f$, $\eps_f$ & the torus $\ker(f-1)\subset\T_\Lambda$, the centralizer of $f$ in $W$, and the sign of $f$ & \ref{sec:input}\\
$T_i$, $W_i$, $\eps_i$ & the same for representatives $f_i$ of the $W$-classes in $WF$ & \ref{sec:input}\\
$Z$, $\overline T_f$ & the deformed center (or a subgroup of it) and the quotient $T_f/Z$ & \ref{sec:input}\\
\midrule
\multicolumn{3}{@{}l}{\emph{Labels}}\\*
$W_x$ & the stabilizer of $x$ modulo $Z$; $x$ is a wall if a reflection fixes it & \ref{sec:jordan}\\
$[i,O,\psi]$, $[x;\rho]$ & the torus labels and the wall labels & \ref{sec:jordan}\\
$\one$, $\St$, $\Sigma$ & the vacuum, the Steinberg label, and the other unipotent labels & \ref{sec:SL2odd}, \ref{sec:rankone}\\
$R_i(y)$, $M_i$ & the Deligne--Lusztig element of $y\in\overline T_i$, and the matrix of its multiplicities & \ref{sec:jordan}\\
$c_x$, $d_y$ & the principal series and cuspidal labels of $\SL_2$ & \ref{sec:SL2odd}\\
\midrule
\multicolumn{3}{@{}l}{\emph{Levels}}\\*
$\mathbf q=(q_f)$, $\langle\ ,\ \rangle_f$ & a level, that is, a quadratic form on each $\overline T_f$, and its bilinear forms & \ref{sec:uniform}\\
$g_f$ & the Gauss phase of $q_f$; the level is aligned if all $\eps_fg_f$ agree & \ref{sec:uniform}\\
$k$ & the level $k$; in relative rank one it is aligned if and only if $\chi_K(k)=-1$ & \ref{sec:symplectic}\\
$\omega$, $Q_0$ & an invariant alternating form on $\Lambda$ and a theta characteristic & \ref{sec:symplectic}\\
$\Lambda^\sharp$, $\Lambda_s$ & the dual of $\Lambda$ for $\omega$, and $\Lambda\cap(s-1)V$ & \ref{sec:symplectic}\\
$\mathbf G(\eps,I)_k$ & the datum of the group $\mathbf G$ at this level; $I$ is omitted if $I=\Z[\eps]$ & \ref{sec:notn}\\
\midrule
\multicolumn{3}{@{}l}{\emph{Modular data}}\\*
$S$, $T$, $\theta$ & the matrices of the datum and the twists, $T=\operatorname{diag}(\theta)$ & \ref{sec:SL2odd}\\
$U$, $S_u$, $X$ & the uniform space, the part of $S$ on $U$, and the block of $S$ on $U^\perp$ & \ref{sec:uniform}\\
$p$, $c$ & the scalar in $(ST)^3=pS^2$ and the central charge, $p=\e(c/8)$ & \ref{sec:SL2odd}\\
$d_a$, $N_{ab}^c$ & the dimensions and the fusion coefficients & \ref{sec:SL2odd}\\
$\cC(A,q)$ & the pointed modular category of a quadratic form $q$ on a finite abelian group $A$ & \ref{sec:SL2odd}\\
$\e(z)$, $\Jac aN$ & $e^{2\pi iz}$ and the Jacobi symbol & \ref{sec:SL2odd}\\*
\bottomrule
\noalign{\vskip6pt}
\captionsetup{font=normalsize}\caption{Common notation, with the section where each symbol is introduced.}\label{tab:notation}
\end{longtable}}

\newpage
\section{Examples of low rank}\label{app:low}
Table~\ref{tab:low} lists the smallest data of each family. The last block is numerical (Remark~\ref{rem:Xrank2}).

{\footnotesize\setlength{\tabcolsep}{5pt}\renewcommand{\arraystretch}{.885}\setlength{\LTcapwidth}{.86\textwidth}
\begin{longtable}{lcccccc}
\toprule
\endhead
\endfoot
\endlastfoot
\multicolumn{7}{l}{$\SL_2$, odd $n$ (rank $n+3$, Theorem~\ref{thm:CG}); $S_{\one\one}^{-2}=(q^2-1)^2/q$}\\*
$n$ & $1$ & $3$ & $5$ & $7$ & $9$ & $11$\\*
$q$ & $\frac12(3+\sqrt5)$ & $\frac12(5+\sqrt{21})$ & $\frac12(7+3\sqrt5)$ & $\frac12(9+\sqrt{77})$ & $\frac12(11+3\sqrt{13})$ & $\frac12(13+\sqrt{165})$\\*
rank & $4$ & $6$ & $8$ & $10$ & $12$ & $14$\\*
$\max N_{ab}^c$ & $1$ & $2$ & $2$ & $2$ & $2$ & $2$\\*
$S_{\one\one}^{-2}$ & $1.309\cdot10^{1}$ & $1.006\cdot10^{2}$ & $3.084\cdot10^{2}$ & $6.843\cdot10^{2}$ & $1.276\cdot10^{3}$ & $2.132\cdot10^{3}$\\
\midrule
\multicolumn{7}{l}{$\SL_2$, $n\equiv2\pmod4$: the factor $\mathcal M$ of $\GL_2$ (rank $2n+6$, Section~\ref{sec:SL2even}); $S_{\one\one}^{-2}=2(q^2-1)^2/q$}\\*
$n$ & $2$ & $6$ & $10$ & $14$ & $18$ & $22$\\*
$q$ & $2+\sqrt3$ & $4+\sqrt{15}$ & $6+\sqrt{35}$ & $8+3\sqrt7$ & $10+3\sqrt{11}$ & $12+\sqrt{143}$\\*
rank & $10$ & $18$ & $26$ & $34$ & $42$ & $50$\\*
$\max N_{ab}^c$ & $2$ & $2$ & $2$ & $2$ & $2$ & $2$\\*
$S_{\one\one}^{-2}$ & $8.957\cdot10^{1}$ & $9.448\cdot10^{2}$ & $3.337\cdot10^{3}$ & $8.032\cdot10^{3}$ & $1.580\cdot10^{4}$ & $2.741\cdot10^{4}$\\
\midrule
\multicolumn{7}{l}{$\SL_2$, $4\mid n$ (rank $\frac n2+5$, Theorem~\ref{thm:evencond}); $S_{\one\one}^{-2}=(q^2-1)^2/(2q)$}\\*
$n$ & $4$ & $8$ & $12$ & $16$ & $20$ & $24$\\*
$q$ & $3+2\sqrt2$ & $5+2\sqrt6$ & $7+4\sqrt3$ & $9+4\sqrt5$ & $11+2\sqrt{30}$ & $13+2\sqrt{42}$\\*
rank & $7$ & $9$ & $11$ & $13$ & $15$ & $17$\\*
$\max N_{ab}^c$ & $2$ & $3$ & $3$ & $3$ & $3$ & $3$\\*
$S_{\one\one}^{-2}$ & $9.325\cdot10^{1}$ & $4.752\cdot10^{2}$ & $1.337\cdot10^{3}$ & $2.871\cdot10^{3}$ & $5.269\cdot10^{3}$ & $8.723\cdot10^{3}$\\
\midrule
\multicolumn{7}{l}{$\SU_3$ (Theorem~\ref{thm:su3}); $S_{\one\one}^{-2}=(q^2-1)^2(q^3+1)^2/(q^2|Z|)$}\\*
$n$ & $1$ & $2$ & $3$ & $4$ & $5$, $\Z[\varphi]$ & $5$, $\Z[\eps]$\\*
$q$ & $\frac12(3+\sqrt5)$ & $2+\sqrt3$ & $\frac12(5+\sqrt{21})$ & $3+2\sqrt2$ & $\frac12(7+3\sqrt5)$ & $\frac12(7+3\sqrt5)$\\*
$|Z|$ & $1$ & $3$ & $1$ & $1$ & $9$ & $3$\\*
rank & $14$ & $16$ & $32$ & $44$ & $18$ & $28$\\*
$\max N_{ab}^c$ & $4$ & $14$ & $8$ & $9$ & $88$ & $30$\\*
$S_{\one\one}^{-2}$ & $1.794\cdot10^{3}$ & $1.123\cdot10^{4}$ & $2.587\cdot10^{5}$ & $1.267\cdot10^{6}$ & $5.216\cdot10^{5}$ & $1.565\cdot10^{6}$\\
\midrule
\multicolumn{7}{l}{${}^2B_2$, odd $N$ (rank $N^2+13$, Theorem~\ref{thm:suz}); $S_{\one\one}^{-2}=(q-1)^2(q^2+1)^2/(2q)$}\\*
$N$ & $3$ & $5$ & $7$ & $9$ & $11$ & $13$\\*
$q$ & $8+3\sqrt7$ & $24+5\sqrt{23}$ & $48+7\sqrt{47}$ & $80+9\sqrt{79}$ & $120+11\sqrt{119}$ & $168+13\sqrt{167}$\\*
rank & $22$ & $38$ & $62$ & $94$ & $134$ & $182$\\*
$\max N_{ab}^c$ & $37$ & $172$ & $292$ & $444$ & $628$ & $844$\\*
$S_{\one\one}^{-2}$ & $4.552\cdot10^{5}$ & $1.220\cdot10^{8}$ & $3.991\cdot10^{9}$ & $5.177\cdot10^{10}$ & $3.948\cdot10^{11}$ & $2.128\cdot10^{12}$\\
\midrule
\multicolumn{7}{l}{${}^2B_2$, even $N$: the minimal modular extension (rank $4N^2+10$, Theorem~\ref{thm:suzeven}); $S_{\one\one}^{-2}=2(q-1)^2(q^2+1)^2/q$}\\*
$N$ & $2$ & $4$ & $6$ & $8$ & $10$ & $12$\\*
$q$ & $3+2\sqrt2$ & $15+4\sqrt{14}$ & $35+6\sqrt{34}$ & $63+8\sqrt{62}$ & $99+70\sqrt2$ & $143+12\sqrt{142}$\\*
rank & $26$ & $74$ & $154$ & $266$ & $410$ & $586$\\*
$\max N_{ab}^c$ & $9$ & $62$ & $114$ & $182$ & $266$ & $366$\\*
$S_{\one\one}^{-2}$ & $9.784\cdot10^{3}$ & $4.526\cdot10^{7}$ & $3.264\cdot10^{9}$ & $6.250\cdot10^{10}$ & $6.025\cdot10^{11}$ & $3.800\cdot10^{12}$\\
\midrule
\multicolumn{7}{l}{${}^2G_2$ (rank $3m^2+17$ or $3m^2+18$, Theorem~\ref{thm:ree}); $S_{\one\one}^{-2}=(q-1)^2(q^3+1)^2/q$}\\*
$m$ & $2$ & $3$ & $4$ & $5$ & $6$ & $7$\\*
$q$ & $5+2\sqrt6$ & $\frac12(25+3\sqrt{69})$ & $23+4\sqrt{33}$ & $\frac12(73+5\sqrt{213})$ & $53+6\sqrt{78}$ & $\frac12(145+7\sqrt{429})$\\*
rank & $30$ & $44$ & $66$ & $92$ & $126$ & $164$\\*
$\max N_{ab}^c$ & $123$ & $1790$ & $4594$ & $9850$ & $18694$ & $32476$\\*
$S_{\one\one}^{-2}$ & $7.543\cdot10^{6}$ & $5.562\cdot10^{9}$ & $4.157\cdot10^{11}$ & $1.073\cdot10^{13}$ & $1.474\cdot10^{14}$ & $1.329\cdot10^{15}$\\
\midrule
\multicolumn{7}{l}{${}^2F_4$ (numerical); $S_{\one\one}^{-2}=(q-1)^2(q^3+1)^2(q^4-1)^2(q^6+1)^2/q^2$}\\*
$N$ & $2$ & $3$ & $4$ & $5$ & $6$ & $7$\\*
$q$ & $3+2\sqrt2$ & $8+3\sqrt7$ & $15+4\sqrt{14}$ & $24+5\sqrt{23}$ & $35+6\sqrt{34}$ & $48+7\sqrt{47}$\\*
rank & $150$ & $452$ & $1206$ & $2754$ & $5528$ & $10050$\\*
$\max N_{ab}^c$ & $6.537\cdot10^{7}$ & $3.385\cdot10^{12}$ & $2.605\cdot10^{15}$ & $2.133\cdot10^{17}$ & $7.620\cdot10^{18}$ & $1.557\cdot10^{20}$\\*
$S_{\one\one}^{-2}$ & $5.553\cdot10^{19}$ & $1.609\cdot10^{31}$ & $2.307\cdot10^{38}$ & $4.887\cdot10^{43}$ & $9.073\cdot10^{47}$ & $3.379\cdot10^{51}$\\*
\bottomrule
\noalign{\vskip6pt}
\captionsetup{font=normalsize}\caption{Data of low rank, with $q=\eps$ and the global dimension $S_{\one\one}^{-2}$ to four significant figures. For $\SL_2$ and $\SU_3$ the lattice is $\Z[\eps]$ unless indicated. For ${}^2F_4$ and $N\ge5$, $\max N_{ab}^c$ is only the leading term of the Verlinde formula.}\label{tab:low}
\end{longtable}}

{\renewcommand{\addcontentsline}[3]{}
\section*{AI declaration}}

The author acknowledges the use of Claude (Anthropic) in the development of this manuscript. This
assistance included suggestions for intermediate claims, proof steps, and corrections, drafting and revision of
expository text, literature and citation searches, and computational checks of the examples. All mathematical
statements, proofs, computational results, and references were independently checked by the author, who
takes sole responsibility for the contents of the paper.

\end{document}